\documentclass[UTF-8,reqno]{amsart}
\usepackage{enumerate}
\usepackage{mhequ}
\usepackage[margin=1.2in]{geometry}
\usepackage{amssymb,url,color, booktabs,nccmath}
\usepackage{mathrsfs}
\usepackage{enumitem}
\usepackage{graphicx}
\usepackage{tikz}
\usepackage{amsthm}
\usepackage{todonotes}
\usepackage{comment}
\usepackage{color}
\usepackage[colorlinks=true]{hyperref}
\hypersetup{
    linkcolor=blue,          
    citecolor=red,        
    filecolor=blue,      
    urlcolor=cyan
}
\definecolor{darkergreen}{rgb}{0.0, 0.5, 0.0}
\usepackage{xcolor}

\numberwithin{equation}{section}
\def\theequation{\arabic{section}.\arabic{equation}}
\newcommand{\be}{\begin{eqnarray}}
\newcommand{\ee}{\end{eqnarray}}
\newcommand{\ce}{\begin{eqnarray*}}
\newcommand{\de}{\end{eqnarray*}}
\newtheorem{theorem}{Theorem}[section]
\newtheorem{lemma}[theorem]{Lemma}
\newtheorem{remark}[theorem]{Remark}
\newtheorem{definition}[theorem]{Definition}
\newtheorem{proposition}[theorem]{Proposition}
\newtheorem{Examples}[theorem]{Example}
\newtheorem{corollary}[theorem]{Corollary}
\newtheorem{assumption}{Assumption}[section]
\newtheorem*{theorem*}{Theorem}
\newtheorem*{informaltheorem*}{Informal statement of main result}
\newtheorem*{remark*}{Remark}

\def\t{\tau}

\def\[{{\Big[}}
\def\]{{\Big]}}
\def\<{{\langle}}
\def\>{{\rangle}}
\def\({{\Big(}}
\def\){{\Big)}}

\def\bx{{\mathbf{x}}}

\def\min{{\mathord{{\rm min}}}}

\def\={&\!\!=\!\!&}

\def\1{{\mathbf{1}}}

\def\geq{\geqslant}
\def\leq{\leqslant}
\def\ge{\geqslant}
\def\le{\leqslant}

\def\t{\tau}

\def\[{{\Big[}}
\def\]{{\Big]}}
\def\<{{\langle}}
\def\>{{\rangle}}
\def\({{\Big(}}
\def\){{\Big)}}

\def\bx{{\mathbf{x}}}

\def\min{{\mathord{{\rm min}}}}

\def\={&\!\!=\!\!&}
\def\bt{\begin{theorem}}
\def\et{\end{theorem}}
\def\bl{\begin{lemma}}
\def\el{\end{lemma}}
\def\br{\begin{remark}}
\def\er{\end{remark}}
\def\bx{\begin{Examples}}
\def\ex{\end{Examples}}
\def\bd{\begin{definition}}
\def\ed{\end{definition}}
\def\bp{\begin{proposition}}
\def\ep{\end{proposition}}
\def\bc{\begin{corollary}}
\def\ec{\end{corollary}}

\def\geq{\geqslant}
\def\leq{\leqslant}
\def\ge{\geqslant}
\def\le{\leqslant}

\def\<{\langle} \def\>{\rangle}

\allowdisplaybreaks

\begin{document}

\title[Discretization of the Fluctuating Active Matter Equation]{\Large Discretization of the Fluctuating Active Matter Equation and Weak Error Estimates}

\author[Federico Cornalba]{\large Federico Cornalba}
\address[F. Cornalba]{Department of Mathematics, University of Bath BA2 7AY, UK}
\email{fc402@bath.ac.uk}

\author[Zhengyan Wu]{\large Zhengyan Wu}
\address[Z. Wu]{Department of Mathematics, Technische Universit\"at M\"unchen, Boltzmannstr. 3, 85748 Garching, Germany}
\email{wuzh@cit.tum.de}

\author[Johannes Zimmer]{\large Johannes Zimmer}
\address[J. Zimmer]{Department of Mathematics, Technische Universit\"at M\"unchen, Boltzmannstr. 3, 85748 Garching, Germany}
\email{jz@tum.de}

\begin{abstract}
Stochastic PDEs (SPDEs) of Fluctuating Hydrodynamics (FH) are pivotal equations used to describe fluctuations in large-scale particle systems. 
While fully quantitative results for numerical discretisations of FH models describing single first-order Langevin particle systems are by now widely available, corresponding results for coupled Langevin systems are more limited in scope, primarily due to the degenerate analytical structure of the drift.
In this paper, we propose and analyse a finite-difference approximation of the FH equation corresponding to a prototypical coupled system of active matter, and we prove fully quantitative weak-error estimates between this discretised FH equation and the finite-dimensional distributions of the particle fluctuations.
Our arguments build on a recently proved equivalence between second-order systems and corresponding FH equations \cite{FMJ25}, and introduce several targeted changes with respect to the structure-preserving setting in \cite{CF23}. These changes,
which include the use of a first-order upwind scheme for spatial transport and conservative differences for angular diffusion and noise, allow us to recover non-negativity of the mean-field-limit, to handle the transport nonlinearity in the orientation variable, and to bypass the difficulties entailed by the lack of the kinetic semigroup formulation tools of the linear Vlasov-Fokker-Planck-Dean-Kawasaki setting.

\end{abstract}


\date{\today}

\maketitle

\setcounter{tocdepth}{1}


\section{Introduction}\label{sec:introduction}

Large-scale particle systems are ubiquitous in the modelling of a broad range of phenomena in plasma physics, fluid dynamics, computational biology, and active matter. 
Despite their modelling importance, particle systems are computationally expensive to simulate whenever the number of particles $N$ is large. Because of this, one often looks for alternative continuous models which can accurately retain and describe the particle system's fluctuations, while at the same time being cheaper to simulate. Such continuous models, which often come in the form of stochastic PDEs (SPDEs), are at the centre of the theory of Fluctuating Hydrodynamics (FH) \cite{Spo12}.

In this paper, we provide a fully quantitative analysis of numerical approximations of FH equations describing \emph{coupled} particle systems (i.e., particle systems whose dynamics is given by two sets of variables). Such a setting is the most natural for several particle systems, as it models -- for example -- inertia. Among these coupled systems, prominent ones are those of so-called \emph{active matter}, in which energy from their environment is converted into particle directed motion. Examples include motile microorganisms, synthetic microswimmers, and self-propelled colloids \cite{BechingerEtAl16}.
In this paper, we focus on the following prototypical $N$-particle system of active matter:
\begin{equation}\label{eq:intro-active-particle-model}
 \begin{aligned}
 dX^i_{1,t}&=\cos\theta_t^i\,dt,\qquad
 dX^i_{2,t}=\sin\theta_t^i\,dt,\qquad
 d\theta_t^i=\sqrt2\,dB_t^i,
 \,\,\,\,\qquad i=1,\ldots,N,
 \end{aligned}
\end{equation}
where the $(B^i)_{i=1,...,N}$ are independent Brownian motions. 
This is a basic active Brownian particle model, with more general variants
incorporating interaction potentials, see
\cite{MarchettiEtAl13,BechingerEtAl16,FodorMarchetti18,CatesTailleur15}.
In \eqref{eq:intro-active-particle-model}, the two sets of variables $X=\{X_1;X_2\} \in \mathbb{T}^2$ and $\theta \in \mathbb{T}$ are position and orientation variables: specifically, \eqref{eq:intro-active-particle-model} describes a two-dimensional system where each particle moves at unit speed in the direction $\theta_t^i$, which in turn evolves according to Brownian diffusion. In particular, the position variables $X$ `feel' the noise indirectly via the orientation variable $\theta$. This is in sharp contrast to what happens for corresponding first-order systems in position variables only, where the stochastic noise acts directly into the position variables dynamics.

The formal SPDE of Fluctuating Hydrodynamics associated with the active matter system \eqref{eq:intro-active-particle-model} is 
\begin{equation}\label{eq:intro-fluctuating-active-matter}
 \partial_t f^N
 =\partial_{\theta\theta}f^N
 -\cos\theta\,\partial_{x_1}f^N
 -\sin\theta\,\partial_{x_2}f^N
 -\sqrt{\frac{2}{N}}\,\partial_\theta\big(\sqrt{f^N}\,\xi\big),
\end{equation}
where $\xi$ is space--angle--time white noise, formally interpreted in the
It\^o sense.
Equation \eqref{eq:intro-fluctuating-active-matter} belongs to a broad class of
second-order Dean--Kawasaki-type equations for which M\"uller, von Renesse, and the third
author~\cite{FMJ25} proved a dichotomy result for the associated martingale formulation: namely, the only possible solution to \eqref{eq:intro-fluctuating-active-matter} is the empirical measure 
\begin{align}\label{emipirical_density}
\mu^N := N^{-1}\sum_{i=1}^N
 \delta_{(X^i_{1,t},X^i_{2,t},\theta_t^i)}
\end{align}
 of the particle system \eqref{eq:intro-active-particle-model}: for this to be the case, the initial data must be atomic and coincide with initial empirical measure. Provably, no martingale solutions exist for other initial data \cite{KLR19,KLR20}.
This result gives a rigorous microscopic interpretation of \eqref{eq:intro-fluctuating-active-matter}, and shows that fluctuations can be captured (in an exact way) on top of the mean-field $\bar f$, which satisfies
$ 
\partial_t\bar f
 =\partial_{\theta\theta}\bar f
 -\cos\theta\,\partial_{x_1}\bar f
 -\sin\theta\,\partial_{x_2}\bar f.
$ 
However, in order to use this equivalence result for mesoscopic description of particle fluctuations in practical uses, one would need a function-valued (rather than atomic) setting which retains as much information as possible for the exact singular solution \eqref{emipirical_density}, while at the same time being amenable for analysis and computation.  
This requires either regularizing or discretizing the equation \eqref{eq:intro-fluctuating-active-matter}.  
To the best of our knowledge, there is no function-valued regularisation solution theory
for \eqref{eq:intro-fluctuating-active-matter}, not even with correlated noise in place
of white noise. The closest available result concerns another second-order FH model, namely a (noise-regularised) version of the 
Vlasov--Fokker--Planck--Dean--Kawasaki (VFP-DK) equation in position $x$ and velocity $\theta$ \cite{HWZ25}. In the VFP-DK model, the drift operator not directly related to nonlocal interactions reads as
$
  \Delta_\theta
  - \theta\cdot\nabla_x 
  + \nabla_\theta\cdot(\theta [\cdot])
$, and is -- crucially -- linear in the variable $\theta$ (which, in this context, refers to a velocity). For VFP-DK, 
Hao, the second and third authors~\cite{HWZ25} proved
probabilistically strong well-posedness for regular noise coefficients and bounded
nonlocal interactions, using renormalized kinetic solutions.  For the square-root
coefficient, they established probabilistically weak existence in the non-interacting
case.  The proof uses kinetic semigroup estimates adapted to the anisotropic scaling of the operator
$\partial_t-\Delta_\theta+\theta\cdot\nabla_x$. 
These estimates transfer regularity from the
diffusive velocity variable $\theta$ to the spatial variable $x$ and give the compactness needed
to construct solutions.  For the active matter system \eqref{eq:intro-active-particle-model}, the transport field
$(\cos\theta,\sin\theta)$ is nonlinear and periodic in the diffusive variable.  The
Kolmogorov scaling used for these semigroup estimates is therefore no longer
available.

Motivated by this difficulty, we develop a structure-preserving
finite-difference model for \eqref{eq:intro-fluctuating-active-matter} and compare it
directly with the fluctuation field of the particle system
\eqref{eq:intro-active-particle-model}. This comparison is natural: both the particle system considered here and the associated equations of fluctuating hydrodynamics describe fluctuations of the system (unlike the mean-field limit, where these fluctuations are no longer visible). The quality of a stochastic approximation is thus in particular judged by the approximation of the particle fluctuations. Our estimates quantify this approximation for a fixed particle number.
Informally, the main result of the paper reads as follows:
%
\begin{informaltheorem*}[summarising Theorem \ref{thm:intro-main}, Theorem \ref{thm:intro-negative}, and Lemma \ref{lem:well-prepared-initial-data}]
 We can produce a suitable linear monotone, structure-preserving finite-difference scheme with mesh-size $h$ (whose solution we denote by $F$) approximating \eqref{eq:intro-fluctuating-active-matter} so that, in the particle high-density regime $Nh^3\gg 1$ (Assumption \ref{ass:scaling}), and under natural compatibility conditions on the initial data for particles and discretised model $F$ (Assumptions \ref{ass:initial-compatibility}), we have the weak error estimate 
   \begin{align}\label{informal-error}
       d_{-2}(F - \mathbb{E}{F},\mu^{N} - \mathbb{E}\mu^N) \lesssim \underbrace{h}_{Err_{num}} + \underbrace{N^{-1/2}}_{Err_{fluct}} + \underbrace{\exp\left\{-C \sqrt{Nh^3}\right\} + \exp\{-c h^{-1}\}}_{Err_{neg}},
   \end{align}
   where $d_{-2}$ denotes a suitable negative Sobolev metric of order 2, and $\mu^N$ as defined in \eqref{emipirical_density} represents the underlying particle system. 
   
\end{informaltheorem*}
The first-order rate in $h$ is intrinsic to our approach: by Godunov's theorem, linear monotone discretisations of transport equations are at most first-order accurate. Monotonicity is essential to our argument (it gives non-negativity of the discrete mean field and mesh-uniform control of the backward flows), while nonlinear high-resolution schemes would typically not lead to the linear forward-backward duality on which the weak-error analysis rests. This differs from the diffusive Dean-Kawasaki setting studied in~\cite{CF23}, where the standard second-order discretisation is already monotone. Higher order in $h$ therefore requires different techniques and is left for future work.

While our result is given for the natural fluctuation order $N^{-1/2}$, one may (subject to sufficient test function regularity) reduce the fluctuation error to higher powers of $N^{-1/2}$ by resorting to a weaker notion of distance, thus obtaining
   \begin{align*}
       d_{-\gamma(j)}(F - \mathbb{E}{F},\mu^{N} - \mathbb{E}\mu^N) \lesssim h + N^{-j/2} + \exp\left\{-C \sqrt{Nh^3}\right\} + \exp\{-c h^{-1}\},
   \end{align*}
   for some suitable $\gamma(j)$, where the index $j$ is tied to the test functions' regularity. This high power fluctuation bound can be obtained since the nonlinear noise is formulated in terms of the exact unknown density, as opposed to an approximation of it: this sets our model apart from noise-linearised models, whose fluctuation order is instead capped at $N^{-1/2}$, see~\cite{CF23}.
   This last aspect, as well as potential extensions to schemes with superlinear-in-$h$ accuracy, are discussed in more detail in Remark \ref{remark_higher_fluct_orders}.
\begin{remark}\label{just_inf_thm}
We comment on a couple of aspects of our informal theorem.
Firstly, the discrepancy between $\mu^{N} - \mathbb{E}\mu^N$ (the particle fluctuations) and $F - \mathbb{E}{F}$ (the fluctuations of the discretisation of \eqref{eq:intro-fluctuating-active-matter}) is quantified in a weak Sobolev norm (rather than, say, in a stronger $L^p$-type norm): weak norms are natural to use for numerical quantitative analysis of FH equations, as these typically only admit purely atomic solutions (as is the case for the empirical density \eqref{emipirical_density} solving \eqref{eq:intro-fluctuating-active-matter}). Furthermore, using weak norms also allows to easily focus the estimates on user-specified regions of space via suitable test functions. 
Secondly, our estimate involves quantifying the probability of the discretised solution $F$ going negative (this is reflected in the exponentially decaying term $Err_{neg}$). In general, positivity preservation for numerical schemes of FH equations is quite tricky and not always possible to achieve. 
At first glance, this may appear counter-intuitive, since the numerical approximations are supposed to mimic the behaviour of `positive' atomic densities (in our case, see \eqref{emipirical_density} and the dichotomy result of ~\cite{FMJ25}). However, the structure of dichotomy result proof does not seem to easily lend itself to positivity preservation: this aspect needs to be addressed via other means, see for example \cite{DKP24} and \cite{DAB25}.
\end{remark}
Despite their pivotal importance, FH equations associated with coupled Langevin systems (like \eqref{eq:intro-fluctuating-active-matter}) have so far received far fewer fully quantitative results concerning numerical discretisation than first-order counterparts (the most notable being the Dean--Kawasaki model \cite{D96,K98}): this appears to be due to several analytical difficulties, above all the degenerate diffusion, hypoellipticity, and anisotropic criticalities, and more generally by the lack of the kinetic semigroup tools (cf. the previously mentioned comparison with the VFP-DK setting). We view the current work as an effort to reduce this gap. In particular, our choice to focus on \eqref{eq:intro-active-particle-model} as the main object of study is strategic: 
namely, \eqref{eq:intro-active-particle-model} is at the same time an active matter system with both prominent modelling relevance, as well as a mathematical object with a sufficiently streamlined analytical structure (in particular, with no external potentials). 
Focusing on \eqref{eq:intro-active-particle-model} therefore allows to present the main contributions of the paper without burdening the analysis.
In the same spirit, we will conduct our analysis on a periodic domain, as this removes the need to deal with the additional and (at the current stage, unnecessary) complication of discretising domains of infinite measure. We expect to be able to generalise the considerations made for the `testground' model \eqref{eq:intro-active-particle-model} to more general active matter systems, e.g., \cite{MarchettiEtAl13,BechingerEtAl16,FodorMarchetti18,CatesTailleur15}.

\subsection{Related literature} 

The equation \eqref{eq:intro-fluctuating-active-matter} belongs to a class of
generalized Dean--Kawasaki type equations. We briefly review the related solution
theories and quantitative approximations of particle fluctuations.

Dean~\cite{D96} proposed an SPDE to describe fluctuations of
particle densities, closely related to Kawasaki's microscopic
derivation of dynamical density functional theory~\cite{K98}. It subsequently became known as the Dean--Kawasaki equation. Without regularization, it
does not in general define a function-valued density.  Konarovskyi, Lehmann, and von
Renesse proved that, for the purely diffusive equation and later for the
equation with smooth interaction potentials, solutions exist only under an
integer-valued condition on the coefficients and are then empirical measures
of finitely many particles~\cite{KLR19,KLR20}. A function-valued mesoscopic
description therefore requires regularizing the noise or the equation.

To study such regularized equations, Fehrman and Gess introduced kinetic solutions
for nonlinear diffusion equations with nonlinear conservative noise~\cite{FG19}.
This formulation allowed them to prove well-posedness and large deviations for generalized Dean--Kawasaki
equations with spatially correlated noise, including the non-Lipschitz square-root
coefficient~\cite{FG24,FG23}. Subsequent work extended the analysis to the whole space and more general
non-stationary Stratonovich noises
\cite{FG25,F25}. Related developments address singular interactions. Wang, the second author, and Zhang studied the
Dean--Kawasaki equation and its connection with the dynamical Ising--Kac model
\cite{WWZ22}, while the second author and Zhang used renormalized kinetic solutions
to prove the corresponding small-noise large-deviation principle~\cite{WZ24}.
In related singular limits, Gess, the second author, and Zhang obtained
higher-order fluctuation expansions~\cite{GWZ24}.

Popat extended the well-posedness theory to bounded domains with Dirichlet boundary
conditions and then proved small-noise central-limit and large-deviation
principles in that setting~\cite{Shyam25,Shyam25-fluc}. Using a different analytical
framework, Martini and Mayorcas
studied an additive-noise approximation of the Keller--Segel--Dean--Kawasaki equation,
establishing local well-posedness via paracontrolled distributions and deriving small-noise asymptotics~\cite{AA25,AA24}.
For kinetic equations, solution theories of the
Vlasov--Fokker--Planck--Dean--Kawasaki equation were developed
in~\cite{FMJ25,HWZ25}, as discussed above.

Quantitative approximations of particle fluctuations have developed alongside
these solution theories. The first author,
Shardlow, and the third author derived a spatially regularized Dean--Kawasaki model
of stochastic wave-equation type from one-dimensional second-order Langevin dynamics, and they
proved existence and uniqueness of mild solutions with high probability in a
suitable small-noise regime~\cite{CSZ19}. For independent particles, Djurdjevac, Kremp, and Perkowski
proved a quantitative weak approximation using Laplace
duality~\cite{DKP24}. More recently, Djurdjevac, Ji,
and Perkowski treated smooth mean-field interactions by means of Kolmogorov equations
on the space of probability measures~\cite{DJP25}. Turning to structure-preserving
spatial discretizations, the first author and Fischer proved weak-error estimates of arbitrarily high order for
independent diffusing particles~\cite{CF23}.  The first author, Fischer, Ingmanns,
and Raithel subsequently extended the argument to weakly interacting systems~\cite{CFIR23}. These papers form the basis of the present analysis, though the investigation of systems of Langevin equations complicates the analysis significantly. We discuss similarities and new ideas in comparison to~\cite{CF23,CFIR23} in Subsection~\ref{strategy}.

\subsection{Structure of the paper}
The structure of this paper is organized as follows.  In Section~\ref{sec-2}, we
spell out the main results (Theorem \ref{thm:intro-main} and \ref{thm:intro-negative}): in order to do this, we introduce the necessary notation, probability spaces, the discrete finite-different setting, the specifics of the particle system, and our structure-preserving
finite-difference model approximating \eqref{eq:intro-fluctuating-active-matter}: properties of the latter are discussed in section~\ref{sec-3}.
Section~\ref{sec:deterministic-estimates} is devoted to
the deterministic maximum principle and backward-flow estimates.
Section~\ref{sec:stochastic-estimates} contains the moment and non-negativity
estimates.  In Section~\ref{sec:weak-error}, we derive the recursive comparison
formula and prove the weak-error and stochastic-moment estimates.
Appendix~\ref{app:initial-data} addresses technical aspects of the construction of well-prepared initial data.

\section{Main results}\label{sec-2}

We provide the necessary details leading up to our main results (Theorems \ref{thm:intro-main} and \ref{thm:intro-negative}).

\subsection{General notation and function spaces}\label{gen_notation}

Throughout the paper, we work on fixed time horizon $T>0$. Furthermore, we set
\begin{equation*}
 \mathbb T:=\mathbb R\slash(2\pi\mathbb Z),\qquad
 \mathcal X:=\mathbb T^2\times\mathbb T,
\end{equation*}
and we integrate on $\mathcal X$ with respect to Lebesgue measure.  For every $1\leq p\leq\infty$, we denote the usual Lebesgue spaces by 
 $L^p(\mathcal X)$.  For an integer $q\geq0$, $C^q(\mathcal X)$ denotes the space of
$q$-times continuously differentiable periodic functions, equipped with
\begin{equation*}
 \|\eta\|_{C^q(\mathcal X)}
 :=\max_{\substack{\alpha\in\mathbb Z_{\geq0}^3\\|\alpha|\leq q}}
 \|\partial^\alpha\eta\|_{L^\infty(\mathcal X)}.
\end{equation*}
For a finite measure
$\mu$ and a bounded measurable function $\eta$ on $\mathcal X$, we write
$\langle\mu,\eta\rangle:=\int_{\mathcal X}\eta\,d\mu$; the same notation denotes the
Lebesgue pairing when the first argument is a function.  For
$\Psi\in C^q(\mathbb R^M)$ and an integer $q\geq1$, the derivative $D^q\Psi(y)$
is a $q$-linear map from $(\mathbb R^M)^q$ to $\mathbb R$.  We use the norms
\begin{equation*}
 \begin{aligned}
 |D^q\Psi(y)|
 &:=\sup_{\substack{v_1,\ldots,v_q\in\mathbb R^M\\
 |v_i|\leq1,\ 1\leq i\leq q}}
 |D^q\Psi(y)[v_1,\ldots,v_q]|,\qquad
 \|D^q\Psi\|_{L^\infty(\mathbb R^M)}
 :=\sup_{y\in\mathbb R^M}|D^q\Psi(y)|,
 \end{aligned}
\end{equation*}
where $|\cdot |$ denotes the Euclidean norm.  Thus we first take the operator norm
at each point $y$ and then the supremum over $\mathbb R^M$.
A general constant $C$ may change from line to line.

Furthermore, we adopt the notation $a^+ := \max\{a;0\}$ and $a^{-} := \min\{a;0\}$.

\subsection{Discrete spaces and difference operators}

Let integer $K\geq7$ be the number of grid points in each periodic coordinate,
and set $h:=2\pi/K\in(0,1)$.  We take the same mesh width in all three coordinates,
so that $h_x=h_\theta=h$.  Let
\begin{equation*}
 \Lambda_x:=(\mathbb Z\slash K\mathbb Z)^2,
 \qquad \Lambda_\theta:=\mathbb Z\slash K\mathbb Z,
 \qquad \mathcal G_h=(h\mathbb Z\slash(2\pi\mathbb Z))^3.
\end{equation*}
In words, $\mathcal G_h$ is the periodic grid in $\mathcal X$ with mesh size $h$.
Let $\pi:\mathbb R^3\to\mathcal X$ be the coordinatewise quotient map modulo $2\pi$.
For $z\in\mathcal G_h$, choose any lift $\widetilde z\in\pi^{-1}(\{z\})\subset\mathbb R^3$ and define
\begin{align}\label{cubes}
 Q_z:=\pi\left(\widetilde z+[-h/2,h/2)^3\right).
\end{align}
Here we remark that $Q_z$ is well-defined and the choice of lift does not affect this definition.  The cells
$(Q_z)_{z\in\mathcal G_h}$ form a measurable partition of $\mathcal X$, and
$|Q_z|=h^3$ for every $z\in\mathcal G_h$.  We identify the space of real-valued grid
functions with $\mathbb R^{\mathcal G_h}$.  Writing
$z=(x_i,\theta_j)=(ih,jh)$, where
$i\in\Lambda_x$ and $j\in\Lambda_\theta$, we abbreviate
$u(z)=u_{i,j}$.  All grid indices are understood modulo $K$.

For every $u,v\in\mathbb R^{\mathcal G_h}$ and $1\leq p<\infty$, set
\begin{equation*}
 \langle u,v\rangle_h =h^3\sum_{z\in\mathcal G_h}u(z)v(z),\qquad
 \|u\|_{L_h^p(\mathcal G_h)}=\left(h^3\sum_{z\in\mathcal G_h}|u(z)|^p\right)^{1/p},
\end{equation*}
with $\|u\|_{L_h^\infty(\mathcal G_h)}=\max_{z\in\mathcal G_h}|u(z)|$.  We denote by $L_h^p(\mathcal G_h)$ the
space $\mathbb R^{\mathcal G_h}$ equipped with this norm.  In particular, $L_h^2(\mathcal G_h)$ is
the Hilbert space associated with $\langle\cdot,\cdot\rangle_h$.  The
restriction operator maps a function $\eta:\mathcal X\to\mathbb R$ to its
grid values and is defined by
\begin{equation}\label{eq:grid-restriction}
 (\mathcal I_h\eta)(z)=\eta(z),\qquad z\in\mathcal G_h.
\end{equation}

Let $e_1,e_2$ denote the canonical basis vectors of $\mathbb Z^2$.  The forward and
backward periodic differences are
\begin{align}
 (\nabla_{x_k}^h u)_{i,j}
 &:=\frac{u_{i+e_k,j}-u_{i,j}}h,
 &
 (\nabla_{x_k}^{-h}u)_{i,j}
 &:=\frac{u_{i,j}-u_{i-e_k,j}}h,
 \qquad k=1,2,\label{eq:spatial-differences}\\
 (\partial_\theta^h u)_{i,j}
 &:=\frac{u_{i,j+1}-u_{i,j}}h,
 &
 (\partial_\theta^{-h}u)_{i,j}
 &:=\frac{u_{i,j}-u_{i,j-1}}h.\label{eq:angular-differences}
\end{align}
The centered second angular difference is defined by 
\begin{equation}\label{eq:discrete-angular-laplacian}
 (\partial_{\theta\theta}^h u)_{i,j}
 :=(\partial_\theta^{-h}\partial_\theta^h u)_{i,j}
 =\frac{u_{i,j+1}-2u_{i,j}+u_{i,j-1}}{h^2}.
\end{equation}
For every $z\in\mathcal G_h$, define 
$e_z(y):=h^{-3/2}I_{\{y=z\}}$, $y\in\mathcal G_h$.  Then $(e_z)_{z\in\mathcal G_h}$ is an
orthonormal basis of $L_h^2(\mathcal G_h)$.

\subsection{Probability notions}

All stochastic bases used below are complete filtered probability spaces satisfying
the usual conditions.  We define the particle system on a stochastic basis
$(\Omega_{\rm p},\mathcal F_{\rm p},(\mathcal F_{{\rm p},t})_{t\geq0},\mathbb P_{\rm p})$
carrying independent standard Brownian motions $(B^i)_{i=1}^N$.  We define the
discrete system, in the probabilistically weak sense, on a possibly different stochastic basis
$(\Omega_h,\mathcal F_h,(\mathcal F_{h,t})_{t\geq0},\mathbb P_h)$ carrying independent
standard Brownian motions $(\beta_z)_{z\in\mathcal G_h}$.  We compare the laws of
the two systems and do not need a coupling.  We suppress the
subscripts on $\mathbb E$, $\mathbb P$, and $\Omega$ whenever
the underlying system is clear.  In particular,
\begin{equation*}
 \|X\|_{L^p(\Omega)}=(\mathbb E|X|^p)^{1/p},\qquad 1\leq p<\infty,
\end{equation*}
with the usual essential-supremum convention for $p=\infty$.  With the orthonormal
basis above, the discrete cylindrical Brownian motion is
\begin{equation}\label{eq:discrete-cylindrical-BM}
 dW_h(t)=\sum_{z\in\mathcal G_h}e_z\,d\beta_z(t).
\end{equation}
We now spell out the notion of weak distance which we will use to measure the discrepancy between particle fluctuations and SPDE fluctuations. 
For every integer $M\geq1$, let $X$ and $Y$ be integrable $\mathbb R^M$-valued random variables defined,
respectively, on probability spaces $(\Omega_X,\mathcal F_X,\mathbb P_X)$ and
$(\Omega_Y,\mathcal F_Y,\mathbb P_Y)$, which need not coincide.  Denote the
corresponding expectations by $\mathbb E_X$ and $\mathbb E_Y$.  For
$r\in\mathbb N$, define
\begin{equation}\label{eq:weak-distance}
 d_{-r}(X,Y):=
 \sup_{\substack{\psi\in C^r(\mathbb R^M)\\
 \psi(0)=0,\ 
 \max_{1\leq q\leq r}\|D^q\psi\|_{L^\infty(\mathbb R^M)}\leq1}}
 \left|\mathbb E_X\psi(X)-\mathbb E_Y\psi(Y)\right|.
\end{equation}

\subsection{Particle system}\label{sec_particle_system}

On the particle stochastic basis introduced above, let the particles start from
deterministic points $z_i^0=(X^i_{1,0},X^i_{2,0},\theta_0^i)\in\mathcal X$, $i=1,\ldots,N$, and solve \eqref{eq:intro-active-particle-model}, recalled here for convenience:
\begin{align*}
 dX^i_{1,t}&=\cos\theta_t^i\,dt,\qquad
 dX^i_{2,t}=\sin\theta_t^i\,dt,\qquad
 d\theta_t^i=\sqrt2\,dB_t^i,
 \qquad i=1,\ldots,N,
\end{align*}
where $(X_1,X_2)\in \mathbb{T}^2$ and $\theta \in \mathbb{T}$. 
The generator of a single active Brownian particle is
\begin{equation}\label{eq:intro-generator}
 L\varphi=\cos\theta\,\partial_{x_1}\varphi
 +\sin\theta\,\partial_{x_2}\varphi+\partial_{\theta\theta}\varphi.
\end{equation}
The drift operator in \eqref{eq:intro-fluctuating-active-matter} is its
adjoint $L^*=\partial_{\theta\theta}-\cos\theta\,\partial_{x_1}
-\sin\theta\,\partial_{x_2}$.

We recall the empirical
measure from \eqref{emipirical_density} and denote its deterministic mean by as
\begin{align*}
 \mu_t^N:=\frac1N\sum_{i=1}^N
 \delta_{(X^i_{1,t},X^i_{2,t},\theta_t^i)},
 \qquad \bar\mu_t^N:=\mathbb E\mu_t^N.
\end{align*}

\subsection{Discretisation of the active matter SPDE \eqref{eq:intro-fluctuating-active-matter}}

We are now ready to introduce the numerical discretisation of \eqref{eq:intro-fluctuating-active-matter}: here, and throughout the paper, this will be denoted by $F=(F(t,z))_{t\in[0,T],\,z\in\mathcal G_h}$. We abbreviate 
$F_{i,j}(t)=F(t, x_i,\theta_j)$.

\begin{definition}[Finite-difference discretisation of active-matter SPDE \eqref{eq:intro-fluctuating-active-matter}]\label{discr-SPDE}
At each grid point $(i,j)$,
we define the dynamics of $F_{i,j}$ as
\begin{equation}\label{eq:discrete-VFP-DK}
\begin{aligned}
dF_{i,j}(t) = \Bigg[
\partial_{\theta\theta}^h F_{i,j}-Trans(F)_{i,j}
\Bigg] dt - \sqrt{\frac{2}{N}}\left( \partial_{\theta}^{-h}
\big(\sqrt{F^+} \, dW_h\big) \right)_{i,j}, 
\qquad F(0)=F_{0,h},
\end{aligned}
\end{equation}
where
\begin{align*}
Trans(F)_{i,j}=&I_{\{\cos(\theta_{j})>0\}}\cos\theta_{j}\frac{F_{i,j}-F_{i-e_1,j}}{h}+I_{\{\cos \theta_{j}<0\}}\cos\theta_{j}\frac{F_{i+e_1,j}-F_{i,j}}{h}\\
&+I_{\{\sin(\theta_{j})>0\}}\sin\theta_{j}\frac{F_{i,j}-F_{i-e_2,j}}{h}+I_{\{\sin \theta_{j}<0\}}\sin\theta_{j}\frac{F_{i+e_2,j}-F_{i,j}}{h}. 
\end{align*}
\end{definition}
Write $a_j=\cos\theta_j$, $b_j=\sin\theta_j$. Recall the sign convention defined at the end of Subsection \ref{gen_notation}.
The discrete counterparts to the operators $L$ and $L^\star$ are defined as
\begin{align}
 L_h^*u={}&\partial_\theta^{-h}\partial_\theta^h u
 -a^+\nabla_{x_1}^{-h}u-a^-\nabla_{x_1}^hu
 -b^+\nabla_{x_2}^{-h}u-b^-\nabla_{x_2}^hu,
 \label{eq:forward-discrete-generator}
\end{align}
and
\begin{align}
 L_h\phi={}&\partial_\theta^{-h}\partial_\theta^h\phi
 +a^+\nabla_{x_1}^h\phi+a^-\nabla_{x_1}^{-h}\phi
 +b^+\nabla_{x_2}^h\phi+b^-\nabla_{x_2}^{-h}\phi.
 \label{eq:backward-discrete-generator}
\end{align}
Note that the drift in \eqref{eq:discrete-VFP-DK} is precisely $L_h^*F$.

\subsection{Main results}

We now turn to the main results of the paper, i.e., to the comparison of the laws of fluctuations of active Brownian particles and discrete SPDE. In order to this, we first need to set some assumptions on scaling regimes, as well as on compatibility of initial conditions.

Let $f_0\in C^\infty(\mathcal X)$ be a probability density satisfying
\begin{equation}\label{eq:intro-initial-bounds}
 0<f_{0,\min}\leq f_0\leq f_{0,\max}<\infty.
\end{equation}

We allow $f_0$ to depend on $N$, while the constants $f_{0,\min}$ and $f_{0,\max}$
are independent of $N$ and the discretisation parameter $h$.
For each $z\in\mathcal G_h$, let $Q_z$ be the periodic
grid cell centred at $z$ (see \eqref{cubes}) and set
\begin{equation}\label{eq:cell-average-initial-data}
 F_{0,h}(z):=h^{-3}\int_{Q_z}f_0(y)\,dy.
\end{equation}


Note that $\langle F_{0,h},1\rangle_h=1$, and the bounds in
\eqref{eq:intro-initial-bounds} also hold for $F_{0,h}$.


\begin{assumption}[Initial conditions]
\label{ass:initial-compatibility}
There is a measurable partition $\{A_k^N\}_{k=1}^N$ of $\mathcal X$ such that
\begin{equation}\label{eq:well-prepared-cells}
 z_k^0\in A_k^N,
 \qquad \frac{a}{N}\leq |A_k^N|\leq\frac{b}{N},
 \qquad \operatorname{diam}(A_k^N)\leq C_{\rm wp}N^{-1/3},
 \qquad k=1,\ldots,N.
\end{equation}
where $\{z^0_k\}$ are the particles initial conditions, and where $a,b,C_{\rm wp}>0$ are independent of $N$ and $h$, and volume and diameter
are taken with respect to Lebesgue measure and the periodic distance on $\mathcal X$.
\end{assumption}

\begin{assumption}[Parameter scaling]\label{ass:scaling}
Assume $h<1$ and $N\geq3$. Furthermore, the mesh size $h$ and particle number $N$ satisfy \begin{equation}\label{eq:intro-scaling}
 h\geq C_*N^{-1/3}|\log N|^{2/3}(1+T),
\end{equation}
where $C_*=C_*(f_{0,\min},f_{0,\max})$ is fixed and sufficiently large.
\end{assumption}

\begin{remark}
Assumption \ref{ass:initial-compatibility} essentially requires particles to be sufficiently spread out at time 0. 
The scaling constraint \eqref{eq:intro-scaling} requires the particle density $Nh^3$ to be  sufficiently large: in this regime, the SPDE is more efficient than direct particle simulation, and the non-negativity error can be controlled effectively.    
\end{remark}

For every $M\in\mathbb N$, observation times
$0<T_1\leq\cdots\leq T_M\leq T$, and smooth test functions
$\varphi_1,\ldots,\varphi_M$ on $\mathcal X$, define the particle and discrete SPDE
fluctuation vectors by testing the centered fields at these observation
times and multiplying by $\sqrt N$:
\begin{align}
 Z_N&:=\left(\sqrt N\left\langle
 \mu_{T_m}^N-\mathbb E\mu_{T_m}^N,\varphi_m\right\rangle\right)_{m=1}^M,
 \label{eq:intro-particle-vector}\\
 Z_{h,N}&:=\left(\sqrt N\left\langle
 F(T_m)-\mathbb EF(T_m),\mathcal I_h\varphi_m\right\rangle_h\right)_{m=1}^M.
 \label{eq:intro-discrete-vector}
\end{align}

We are now ready to state our main results.

\begin{theorem}[Weak error bound between particle fluctuations and discretised SPDE fluctuations]
\label{thm:intro-main}
Suppose that Assumption~\ref{ass:scaling} holds.
 Let $F$ be the solution to \eqref{eq:discrete-VFP-DK}, and with initial datum $F_0$ defined in \eqref{eq:cell-average-initial-data}. For 
$\varphi_m\in C^\infty(\mathcal X)$,  $m=1,\ldots,M$, consider $Z_{N}$ and $Z_{h,N}$ as in \eqref{eq:intro-particle-vector} and \eqref{eq:intro-discrete-vector}. Then
\begin{equation}\label{eq:intro-main-bound}
 d_{-2}(Z_{h,N},Z_N)
 \leq C\left(
 h+N^{-1/2}+\mathcal E_{\rm init}(N,h;4)
 +\mathcal E_{\rm neg}(N,h)
 \right)
\end{equation}
where $d_{-2}$ is defined in \eqref{eq:weak-distance}, where
\begin{equation}\label{eq:negative-error}
 \mathcal E_{\rm neg}(N,h):=
 \mathbb E\left[\sup_{0\leq t\leq T}\|F^-(t)\|_{L_h^2(\mathcal G_h)}^2\right]^{1/2},
\end{equation}
and where
\begin{equation}\label{eq:initial-error}
 \mathcal E_{\rm init}(N,h;4):=
 \sup_{\substack{\eta\in C^4(\mathcal X)\\\|\eta\|_{C^4(\mathcal X)}\leq1}}
 \left|\langle\mu_0^N,\eta\rangle
 -\langle F_{0,h},\mathcal I_h\eta\rangle_h\right|.
\end{equation}
The constant may depend on $M,T$, the test functions, and the bounds in
\eqref{eq:intro-initial-bounds}, but is independent of $N$ and $h$. Bounds for $\mathcal E_{\rm neg}(N,h)$ and $\mathcal E_{\rm init}(N,h;4)$ are provided in Theorem \ref{thm:intro-negative} and Lemma \ref{lem:well-prepared-initial-data} below.
\end{theorem}

Estimate \eqref{eq:intro-main-bound} is the first-step analogue of the weak-error estimates in \cite{CF23},
with first-order error in $h$ stemming from  the first-order upwind discretisation of the transport (cf. Definition \ref{discr-SPDE}).
It applies to every global weak solution $F$ of the discrete equation \eqref{eq:discrete-VFP-DK}.

We now provide suitable bounds for $\mathcal E_{\rm init}(N,h;4)$ (the discrepancy in initial data) and $\mathcal E_{\rm neg}(N,h)$ (the error incurred due to negativity of the scheme). Specifically, we show that $\mathcal E_{\rm init}(N,h;4)$ can be absorbed into the term of order $h$ under Assumption \ref{ass:initial-compatibility}, and that $\mathcal E_{\rm neg}(N,h)$ is exponentially small in the natural scaling regimes of Assumption \ref{ass:scaling}.

\begin{theorem}[Bound of negative part of discretised SPDE]
\label{thm:intro-negative}
Under \eqref{eq:intro-initial-bounds} and Assumption \ref{ass:scaling}, every global weak
solution $F$ described above satisfies
\begin{equation}\label{eq:intro-negative-bound}
 \mathcal E_{\rm neg}(N,h)^2
 \leq C\left[
 \exp\left(-\frac{f_{0,\min}\sqrt{Nh^3}}
 {C\sqrt{f_{0,\max}}}\right)+\exp(-c/h)
 \right],
\end{equation}
where $C,c>0$ are independent of $N$ and $h$.
\end{theorem}

\begin{lemma}
\label{lem:well-prepared-initial-data}
Under Assumption~\ref{ass:initial-compatibility} and \eqref{eq:intro-scaling}, there
exists a smooth probability density $f_0$ satisfying
\eqref{eq:intro-initial-bounds} with $f_{0,\min}=1/b$ and $f_{0,\max}=1/a$, and
\begin{equation}\label{eq:initial-consistency-assumption}
 \mathcal E_{\rm init}(N,h;4)\leq C_{\rm init}h,
\end{equation}
where $C_{\rm init}$ is independent of $N$ and $h$.
\end{lemma}

\subsection{Proof strategy, challenges addressed, and broader scope of our results}\label{strategy}
Theorem \ref{thm:intro-main} follows the weak-error argument of the first author and Fischer~\cite{CF23}.
The key idea is to propagate the terminal test functions $\{\varphi_m\}_{m=1}^{M}$ backwards in time by using the generator of the particles. Pairing these solutions
with the corresponding fluctuation fields, the linear
drift terms cancel by forward--backward duality, and then we are left with the initial error,
the difference of the martingale brackets, and the error from the possible negative
part of the discretised scheme. Regarding the martingale term, the conservative noise in the angular variable gives a quadratic-variation density containing
products of the form
$2\partial_\theta\phi^k\partial_\theta\phi^\ell$, whereas its discrete counterpart
contains the corresponding products of angular differences.  Comparing them requires
to use gradient estimates for the backward test-function flows.  In the argument of
the first author and Fischer~\cite{CF23}, energy estimates for the backward equations give these
bounds and close the recursive weak-error estimate.  The cancellation is the same
for the present kinetic model, but the required estimates need a different treatment.

The first difficulty is that the transport velocity $(\cos\theta,\sin\theta)$
depends nonlinearly and inhomogeneously on the angular variable, in which diffusion
and stochastic forcing also act.  A centered discretization of transport is not
monotone and therefore
does not provide the positivity and mesh-independent maximum-principle estimates
required in the stochastic analysis.  We therefore split the transport coefficients
and use the corresponding upwind discretization.  Since formal discrete integration
by parts alone does not give the required bounds, we prove the maximum principle
directly in Lemma~\ref{lem-maximum}.  It preserves the strict lower and upper bounds
of the deterministic discrete mean field limit.  The same monotonicity gives an $L^\infty$
contraction for the discrete backward flow.

The second difficulty concerns derivatives. Recalling the notation $a^+:=\max\{a,0\}$ and $a^-:=\min\{a,0\}$ for any $a\in\mathbb{R}$, since the split coefficients
$(\cos\theta)^\pm$ and $(\sin\theta)^\pm$ depend on $\theta$ and are only Lipschitz
at their sign changes, angular differences do not commute with the upwind transport
operator.  The maximum principle, discrete energy estimates, and commutator
estimates give the mesh-uniform stability in
Lemma~\ref{lem:discrete-backward-stability}.  We then compare the continuous and
discrete flows in Lemma~\ref{lem:test-flow-consistency}, including products of their
angular gradients.  These estimates allow us to compare the martingale brackets in
the recursion approach.  Since the stochastic grid field may
be negative, we also estimate the error from replacing $F^+$ by $F$, using stopped
moment estimates and time-increment estimates.

\begin{remark}\label{remark_higher_fluct_orders}
The errors in $h$ and $N$ come from different steps of the argument.  The first-order
error in $h$ is due to the upwind discretization.  Higher-order difference operators
would formally improve the consistency error, but the challenge is the non-negativity of the scheme (see the discussion below \eqref{informal-error}). With the non-constant transport
coefficients considered here, a generic higher-order scheme is not monotone, and its
discrete mean field may become negative. In principle, a possible avenue to obtain non-negativity for the higher order scheme might be proving uniform
convergence of the discrete mean field to the strictly positive continuous mean
field and then taking $h$ sufficiently small to recover non-negativity (see \cite[Section 5]{ACS26} for related discussions).  Here we retain
the first-order upwind scheme, for which a discrete maximum principle gives
non-negativity directly.  For variable transport coefficients, this positivity
requirement distinguishes our choice of scheme from the setting of \cite{CF23}.

The term of order $N^{-1/2}$ in \eqref{eq:intro-main-bound} comes from stopping the recursive weak-error expansion
after the first step.  In the proof of
Proposition~\ref{prop:one-step-comparison}, the factor
$\partial_{k\ell}\Psi_s(\boldsymbol M_s^{h,N})$ appearing in
\eqref{eq:one-step-remainder-explicit} is bounded using uniform estimates.  If
$\Psi$ and the underlying test functions have sufficiently high regularity, one can
instead apply the chain rule to the augmented observables generated by this term and
continue the recursion.  As in \cite{CF23}, each further step gives an additional
factor $N^{-1/2}$ and thus higher-order errors in powers of $N^{-1/2}$.  The argument
would be the same, but the additional terms would considerably lengthen the proof, thus we restrict the present paper to the first step. In any case, this improvement would concern only the recursive fluctuation remainder, not
 the numerical error (inherent to the numerical method) or the  non-negativity error (which is an a priori
bound for the original discrete dynamics, thus unaffected by the recursion).  
\end{remark}

\section{Properties of the discretised SPDE \eqref{eq:intro-fluctuating-active-matter}}\label{sec-3}

We provide useful results concerning the discretised SPDE model \eqref{eq:intro-fluctuating-active-matter}.
For every $z\in\mathcal G_h$, define
\begin{equation}\label{eq:discrete-noise-coefficient}
 \mathcal B_{h,z}(u):=-\partial_\theta^{-h}(\sqrt{u^+}\,e_z).
\end{equation}

\begin{lemma}
\label{lem:structural-identities}
For all grid functions $u,\phi,\psi:\mathcal G_h\to\mathbb R$, the following identities (
adjointness, mass conservation, and quadratic-variation) hold:
\begin{align}
 \langle L_h^*u,\phi\rangle_h&=\langle u,L_h\phi\rangle_h,
 \label{eq:discrete-adjointness}\\
 \langle L_h^*u,1\rangle_h&=0,
 \qquad \langle\mathcal B_{h,z}(u),1\rangle_h=0,
 \label{eq:discrete-conservation}\\
 \sum_{z\in\mathcal G_h}
 \langle\mathcal B_{h,z}(u),\phi\rangle_h
 \langle\mathcal B_{h,z}(u),\psi\rangle_h
 &=\left\langle u^+,
 \partial_\theta^h\phi\,\partial_\theta^h\psi\right\rangle_h.
 \label{eq:discrete-carre-du-champ}
\end{align}
\end{lemma}

\begin{proof}
Periodicity gives the summation-by-parts formulas
\begin{equation}\label{eq:discrete-sbp-proof}
 \langle\partial_\theta^{-h}u,\phi\rangle_h
 =-\langle u,\partial_\theta^h\phi\rangle_h,
 \qquad
 \langle\nabla_{x_k}^{-h}u,\phi\rangle_h
 =-\langle u,\nabla_{x_k}^h\phi\rangle_h.
\end{equation}
Since $a_j$ and $b_j$ do not depend on the spatial index, they commute with 
the corresponding spatial differences.  Applying \eqref{eq:discrete-sbp-proof} to
each term of \eqref{eq:forward-discrete-generator} gives
$\langle L_h^*u,\phi\rangle_h=\langle u,L_h\phi\rangle_h$.
Taking $\phi=1$ yields $\langle L_h^*u,1\rangle_h=0$, and
\eqref{eq:discrete-noise-coefficient} and \eqref{eq:discrete-sbp-proof} similarly give
$\langle\mathcal B_{h,z}(u),1\rangle_h=0$.

For the quadratic-variation identity \eqref{eq:discrete-carre-du-champ}, recall that
$e_z(y)=h^{-3/2}I_{\{y=z\}}$, so
\begin{equation*}
 \langle\sqrt{u^+}e_z,\partial_\theta^h\phi\rangle_h
 =h^{3/2}\sqrt{u^+(z)}\,\partial_\theta^h\phi(z).
\end{equation*}
Thus \eqref{eq:discrete-sbp-proof} gives
\begin{align*}
 \sum_{z\in\mathcal G_h}\langle\mathcal B_{h,z}(u),\phi\rangle_h
 \langle\mathcal B_{h,z}(u),\psi\rangle_h&=\sum_{z\in\mathcal G_h}\langle\sqrt{u^+}e_z,\partial_\theta^h\phi\rangle_h
 \langle\sqrt{u^+}e_z,\partial_\theta^h\psi\rangle_h\\
 &=h^3\sum_{z\in\mathcal G_h}u^+(z)\,
 \partial_\theta^h\phi(z)\,\partial_\theta^h\psi(z)\\
 &=\left\langle u^+,\partial_\theta^h\phi\,
 \partial_\theta^h\psi\right\rangle_h.
\end{align*}
\end{proof}

We consider probabilistically weak solutions of the finite-dimensional It\^o
system \eqref{eq:discrete-VFP-DK}.  The stochastic basis and driving Brownian
motions are part of the solution, and the equation holds in the It\^o integral
sense.  This is analogous to the formulation in
\cite[Section~3.2, Definition FD-DK]{CF23}.

\begin{proposition}
\label{prop:discrete-wellposedness}
For every fixed $N$ and $h$, the discrete stochastic evolution system
\eqref{eq:discrete-VFP-DK} admits a global
probabilistically weak solution with continuous trajectories.  Every such solution conserves its total mass
and satisfies finite polynomial moment bounds on bounded time intervals. 
\end{proposition}

\begin{proof}
For fixed $h$, equation \eqref{eq:discrete-VFP-DK} is an SDE on the finite-dimensional
space $\mathbb R^{\mathcal G_h}$.  Its drift is linear.  Its diffusion coefficient is
continuous because $r\mapsto\sqrt{r^+}$ is continuous.  Moreover, with a constant that
may depend on $h$,
\begin{align}
 \sum_{z\in\mathcal G_h}\|\mathcal B_{h,z}(u)\|_{L_h^2(\mathcal G_h)}^2
 &\leq \frac4{h^2}\sum_{z\in\mathcal G_h}\|\sqrt{u^+}e_z\|_{L_h^2(\mathcal G_h)}^2
 =\frac4{h^2}\sum_{z\in\mathcal G_h}u^+(z)
 \leq C_h(1+\|u\|_{L_h^2(\mathcal G_h)}^2).
 \label{eq:noise-linear-growth}
\end{align}
The coefficients are continuous and have linear growth.  The standard weak
existence theorem for finite-dimensional SDEs, applied first up to the exit time from a
ball, gives a weak solution up to its explosion time.

To rule out explosion, we first compute $\langle u,L_h^*u\rangle_h$.
Expanding the discrete Laplacian and transport terms, we obtain
\begin{align*}
\langle u,L_h^*u\rangle_h
=&h^3\sum_{i\in\Lambda_x}\sum_{j\in\Lambda_\theta}
u_{i,j}\partial_{\theta\theta}^hu_{i,j}\\
&-h^2\sum_{i\in\Lambda_x}\sum_{j\in\Lambda_\theta}
I_{\{\cos(\theta_j)>0\}}\cos\theta_j
u_{i,j}(u_{i,j}-u_{i-e_1,j})\\
&-h^2\sum_{i\in\Lambda_x}\sum_{j\in\Lambda_\theta}
I_{\{\cos(\theta_j)<0\}}\cos\theta_j
u_{i,j}(u_{i+e_1,j}-u_{i,j})\\
&-h^2\sum_{i\in\Lambda_x}\sum_{j\in\Lambda_\theta}
I_{\{\sin(\theta_j)>0\}}\sin\theta_j
u_{i,j}(u_{i,j}-u_{i-e_2,j})\\
&-h^2\sum_{i\in\Lambda_x}\sum_{j\in\Lambda_\theta}
I_{\{\sin(\theta_j)<0\}}\sin\theta_j
u_{i,j}(u_{i+e_2,j}-u_{i,j}).
\end{align*}
Using discrete summation by parts, the Laplacian term gives
\begin{align*}
h^3\sum_{i\in\Lambda_x}\sum_{j\in\Lambda_\theta}
u_{i,j}\partial_{\theta\theta}^hu_{i,j}
=-h^3\sum_{i\in\Lambda_x}\sum_{j\in\Lambda_\theta}
\left|\frac{u_{i,j+1}-u_{i,j}}h\right|^2
=-\|\partial_\theta^hu\|_{L_h^2(\mathcal G_h)}^2.
\end{align*}
For the first transport term, periodicity gives
\begin{align*}
\sum_{i\in\Lambda_x}u_{i,j}(u_{i,j}-u_{i-e_1,j})
=\frac12\sum_{i\in\Lambda_x}(u_{i,j}-u_{i-e_1,j})^2\geq0.
\end{align*}
For the second transport term, we similarly have
\begin{align*}
\sum_{i\in\Lambda_x}u_{i,j}(u_{i+e_1,j}-u_{i,j})
=-\frac12\sum_{i\in\Lambda_x}(u_{i+e_1,j}-u_{i,j})^2\leq0.
\end{align*}
Since $\cos\theta_j>0$ in the first term and $\cos\theta_j<0$ in the
second, both transport contributions are non-positive.
The remaining two terms are treated in the same way, with $e_1$ and
$\cos\theta_j$ replaced by $e_2$ and $\sin\theta_j$.
We obtain
\begin{align}
 \langle u,L_h^*u\rangle_h
 ={}&-\|\partial_\theta^hu\|_{L_h^2(\mathcal G_h)}^2
 -\frac {h^2}2\sum_{i\in\Lambda_x}\sum_{j\in\Lambda_\theta}
 a_j^+|u_{i,j}-u_{i-e_1,j}|^2
 -\frac {h^2}2\sum_{i\in\Lambda_x}\sum_{j\in\Lambda_\theta}
 (-a_j^-)|u_{i+e_1,j}-u_{i,j}|^2\nonumber\\
 &-\frac {h^2}2\sum_{i\in\Lambda_x}\sum_{j\in\Lambda_\theta}
 b_j^+|u_{i,j}-u_{i-e_2,j}|^2
 -\frac {h^2}2\sum_{i\in\Lambda_x}\sum_{j\in\Lambda_\theta}
 (-b_j^-)|u_{i+e_2,j}-u_{i,j}|^2
 \leq0.
 \label{eq:drift-dissipativity}
\end{align}
Let $\tau_R=\inf\{t\geq0:\|F(t)\|_{L_h^2(\mathcal G_h)}\geq R\}$.  It\^o's formula,
\eqref{eq:noise-linear-growth}, and \eqref{eq:drift-dissipativity} show that
\begin{equation*}
 \mathbb E\big[1+\|F(t\wedge\tau_R)\|_{L_h^2(\mathcal G_h)}^2\big]
 \leq 1+\|F_{0,h}\|_{L_h^2(\mathcal G_h)}^2
 +C_{h,N}\int_0^t
 \mathbb E\big[1+\|F(s\wedge\tau_R)\|_{L_h^2(\mathcal G_h)}^2\big]ds.
\end{equation*}
Gronwall's lemma yields a bound independent of $R$, and
$\mathbb P(\tau_R\leq T)\to0$ as $R\to\infty$, and the solution is global.

Using Lemma~\ref{lem:structural-identities}, we deduce
\begin{equation*}
 d\langle F(t),1\rangle_h
 =\langle L_h^*F(t),1\rangle_hdt
 +\sqrt{\frac2N}\sum_{z\in\mathcal G_h}
 \langle\mathcal B_{h,z}(F(t)),1\rangle_h d\beta_z(t)=0
\end{equation*}
and this entails that the total mass in conserved.  We now turn to the polynomial
moment bounds.  Apply It\^o's formula to
$(1+\|F\|_{L_h^2(\mathcal G_h)}^2)^{p/2}$, stop at $\tau_R$, and use
\eqref{eq:noise-linear-growth}.  The Burkholder--Davis--Gundy inequality followed by
Young's inequality gives
\begin{equation*}
 \mathbb E\sup_{0\leq t\leq T}(1+\|F(t\wedge\tau_R)\|_{L_h^2(\mathcal G_h)}^2)^{p/2}
 \leq C_{p,h,N,T}(1+\|F_{0,h}\|_{L_h^2(\mathcal G_h)}^p).
\end{equation*}
Letting $R\to\infty$ proves the asserted polynomial moment bounds. 
\end{proof}

The moment bounds in Proposition~\ref{prop:discrete-wellposedness} make the
stochastic integral a true martingale on bounded time intervals.  Taking
expectations, we obtain the following equation for the mean $\bar F$ from
Section~\ref{sec-2}:
\begin{equation}\label{eq:discrete-meanfield}
\begin{aligned}
\partial_t\bar{F}_{i,j}(t) = \Bigg[
\partial_{\theta\theta}^h \bar{F}_{i,j}-Trans(\bar{F})_{i,j}
\Bigg],\qquad \bar F(0)=F_{0,h}.
\end{aligned}
\end{equation}

For a grid test function $\varphi^h$, define the discrete fluctuation field by
\begin{equation*}
 \mathcal{Y}^{h,N}_t(\varphi^h)
 :=\sqrt N\langle F(t)-\bar F(t),\varphi^h\rangle_h.
\end{equation*}
It satisfies
\begin{equation}\label{eq:discrete-fluctuation}
 d\mathcal Y_t^{h,N}(\varphi^h)
 =\mathcal Y_t^{h,N}(L_h\varphi^h)dt
 +\sqrt2\sum_{z\in\mathcal G_h}
 \langle\mathcal B_{h,z}(F(t)),\varphi^h\rangle_h d\beta_z(t).
\end{equation}

\vspace{0.5em}

\noindent\textbf{Corresponding active matter particle system:}
Recall the definition of empirical measure $\mu_t^N$, and of its mean
$\bar\mu_t^N$ defined in subsection \ref{sec_particle_system}.
Its fluctuation field is defined by 
$$
\mathcal{Y}^N_t(\varphi) := \sqrt{N} \left\langle \mu_t^N - \bar\mu_t^N,\varphi \right\rangle,\quad \text{for every }\varphi\in C^\infty(\mathcal X). 
$$
Applying It\^o's formula to smooth test functions and taking expectations, we deduce that the mean measure $\bar\mu_t^N=\mathbb E\mu_t^N$ solves
\begin{align}\label{eq:particle-mean-equation}
\partial_t\bar\mu_t^N
&=\partial_{\theta\theta}\bar\mu_t^N-\cos\theta\partial_{x_1}\bar\mu_t^N
-\sin\theta\partial_{x_2}\bar\mu_t^N,\qquad \bar\mu_0^N=\mu_0^N,
\end{align}
in the distributional sense.
Furthermore, for every smooth test function $\varphi$, It\^o's formula gives
\begin{equation}\label{eq:particle-fluctuation}
 d\mathcal Y_t^N(\varphi)=\mathcal Y_t^N(L\varphi)dt
 +\sqrt{\frac2N}\sum_{m=1}^N
 \partial_\theta\varphi(X^m_{1,t},X^m_{2,t},\theta_t^m)dB_t^m.
\end{equation}

\section{Deterministic estimates}\label{sec:deterministic-estimates}
We first prove a maximum principle for the discrete mean-field equation
\eqref{eq:discrete-meanfield}, which we recall here for convenience:
\begin{align*}
\partial_t\bar{F}_{i,j}(t)=\partial_{\theta\theta}^h\bar{F}_{i,j}-Trans(\bar{F})_{i,j},
\qquad \bar{F}_{i,j}(0)=F_{0,h}(i,j), 
\end{align*}
Note that (due to linearity) the above is also the deterministic equation
obtained by removing the noise from \eqref{eq:discrete-VFP-DK}. 
Here $Trans$ is the upwind transport operator introduced in Definition~\ref{discr-SPDE}, with $\partial_{\theta\theta}^h-Trans=L_h^*$ (cf. 
\eqref{eq:forward-discrete-generator}).

\begin{lemma}\label{lem-maximum}
Under \eqref{eq:intro-initial-bounds}, the solution $\bar F$ of
\eqref{eq:discrete-meanfield}, with initial datum $F_{0,h}$ defined by
\eqref{eq:cell-average-initial-data} satisfies
\begin{align*}
f_{0,\min}\leq \bar{F}_{i,j}(t)\leq f_{0,\max},
\end{align*}
for every $i\in\Lambda_x$, $j\in\Lambda_\theta$, and $t\in[0,T]$.
\end{lemma}

\begin{proof}
We only prove the lower bound since the upper bound follows by the same argument. Let
$$
S(\zeta)=\frac{1}{2}\big(\max\{-\zeta,0\}\big)^2.
$$
Then
\begin{align*}
S'(\zeta)=\zeta I_{\{\zeta\leq0\}}.
\end{align*}
By the chain rule,
\begin{align}\label{evol_S}
\partial_t S(\bar{F}_{i,j}-f_{0,\min})
= S'(\bar{F}_{i,j}-f_{0,\min})
\left(\partial_{\theta\theta}^h\bar{F}_{i,j}-Trans(\bar{F})_{i,j}\right).
\end{align}

After summing over $i\in\Lambda_x$ and $j\in\Lambda_\theta$, we first
estimate the discrete Laplacian term on the right-hand side of \eqref{evol_S}.
Discrete summation by parts gives
\begin{align}
&\sum_{i\in\Lambda_x}\sum_{j\in\Lambda_\theta}
S'(\bar{F}_{i,j}-f_{0,\min})\partial_{\theta\theta}^h\bar{F}_{i,j}\notag\\
&\quad=-\frac{1}{h^2}
\sum_{i\in\Lambda_x}\sum_{j\in\Lambda_\theta}
\left(S'(\bar{F}_{i,j+1}-f_{0,\min})
-S'(\bar{F}_{i,j}-f_{0,\min})\right)
(\bar{F}_{i,j+1}-\bar{F}_{i,j}).\label{ibp}
\end{align}
Every summand on the right-hand side is non-positive, as can be checked in the
following four cases for a fixed time $t\in[0,T]$.

\medskip
\noindent\textbf{Case 1.} $\bar{F}_{i,j+1},\bar{F}_{i,j}\geq f_{0,\min}$. In this case,
\begin{align*}
-\frac{1}{h^2}
\left(S'(\bar{F}_{i,j+1}-f_{0,\min})-S'(\bar{F}_{i,j}-f_{0,\min})\right)
(\bar{F}_{i,j+1}-\bar{F}_{i,j})=0.
\end{align*}

\medskip
\noindent\textbf{Case 2.} $\bar{F}_{i,j+1},\bar{F}_{i,j}\leq f_{0,\min}$. In this case,
\begin{align*}
&-\frac{1}{h^2}
\left(S'(\bar{F}_{i,j+1}-f_{0,\min})-S'(\bar{F}_{i,j}-f_{0,\min})\right)
(\bar{F}_{i,j+1}-\bar{F}_{i,j})\\
=&-\frac{1}{h^2}(\bar{F}_{i,j+1}-\bar{F}_{i,j})^2\leq 0.
\end{align*}

\medskip
\noindent\textbf{Case 3.} $\bar{F}_{i,j}\leq f_{0,\min}\leq \bar{F}_{i,j+1}$. In this case,
\begin{align*}
&-\frac{1}{h^2}
\left(S'(\bar{F}_{i,j+1}-f_{0,\min})-S'(\bar{F}_{i,j}-f_{0,\min})\right)
(\bar{F}_{i,j+1}-\bar{F}_{i,j})\\
=&\frac{1}{h^2}(\bar{F}_{i,j}-f_{0,\min})
(\bar{F}_{i,j+1}-\bar{F}_{i,j})\leq 0.
\end{align*}

\medskip
\noindent\textbf{Case 4.} $\bar{F}_{i,j+1}\leq f_{0,\min}\leq \bar{F}_{i,j}$. In this case,
\begin{align*}
&-\frac{1}{h^2}
\left(S'(\bar{F}_{i,j+1}-f_{0,\min})-S'(\bar{F}_{i,j}-f_{0,\min})\right)
(\bar{F}_{i,j+1}-\bar{F}_{i,j})\\
=&-\frac{1}{h^2}(\bar{F}_{i,j+1}-f_{0,\min})
(\bar{F}_{i,j+1}-\bar{F}_{i,j})\leq 0.
\end{align*}
For the transport term in \eqref{evol_S}, we treat only the
$x_1$-direction.  Since the $x_2$-term differs only by replacing $\cos\theta_j$ and $e_1$
with $\sin\theta_j$ and $e_2$, so the same sign decomposition and periodic summation apply, then the $x_2$-direction is identical.
Set $a_j=\cos\theta_j$ and define

\begin{align*}
T_1
=&\sum_{i\in\Lambda_x}\sum_{j\in\Lambda_\theta}
S'(\bar F_{i,j}-f_{0,\min})
\Big[
I_{\{a_j>0\}} a_j \frac{\bar F_{i,j}-\bar F_{i-e_1,j}}{h}
+ I_{\{a_j<0\}} a_j \frac{\bar F_{i+e_1,j}-\bar F_{i,j}}{h}
\Big].
\end{align*}
Write $T_1=T_{1,+}+T_{1,-}$ according to the sign of $a_j$.  Since $S$ is convex,
\begin{equation*}
 S'(r)(r-s)\geq S(r)-S(s),
 \qquad r,s\in\mathbb R.
\end{equation*}
For $a_j>0$, apply this inequality with
$r=\bar F_{i,j}-f_{0,\min}$ and
$s=\bar F_{i-e_1,j}-f_{0,\min}$.  Periodicity gives
\begin{align*}
 T_{1,+}
 &\geq \sum_{i\in\Lambda_x}\sum_{j\in\Lambda_\theta}
 \frac{I_{\{a_j>0\}}a_j}{h}
 \left[S(\bar F_{i,j}-f_{0,\min})
 -S(\bar F_{i-e_1,j}-f_{0,\min})\right]=0.
\end{align*}
For $a_j<0$, convexity equivalently gives
$S'(r)(s-r)\leq S(s)-S(r)$.  Since multiplication by $a_j<0$ reverses this
inequality, we obtain
\begin{align*}
 T_{1,-}
 &\geq \sum_{i\in\Lambda_x}\sum_{j\in\Lambda_\theta}
 \frac{I_{\{a_j<0\}}a_j}{h}
 \left[S(\bar F_{i+e_1,j}-f_{0,\min})
 -S(\bar F_{i,j}-f_{0,\min})\right]=0.
\end{align*}
We have $T_1\geq0$, so the $x_1$-transport contribution $-T_1$ in
\eqref{evol_S} is non-positive.

Combining the diffusion and transport estimates in \eqref{evol_S}, we obtain
\begin{align*}
\frac{d}{dt}\sum_{i\in\Lambda_x}\sum_{j\in\Lambda_\theta}
S(\bar F_{i,j}-f_{0,\min}) \le 0.
\end{align*}
Since $S(\bar F_{i,j}(0)-f_{0,\min})=0$, it follows that
\begin{align*}
\sum_{i\in\Lambda_x}\sum_{j\in\Lambda_\theta}
S(\bar F_{i,j}(t)-f_{0,\min})=0,
\end{align*}
which implies
\begin{align*}
\bar F_{i,j}(t)\ge f_{0,\min},
\quad \forall i\in\Lambda_x,\ j\in\Lambda_\theta,\ t\in[0,T].
\end{align*}

The upper bound follows by applying the same argument to the convex function
$S(\zeta)=\frac12(\zeta^+)^2$ and the shifted variable
$\bar F-f_{0,\max}$.
\end{proof}

Following \cite{CF23}, we propagate terminal test functions backward so
that their time derivatives cancel the linear forward drift when paired with the
fluctuation fields.  The estimates below control these backward flows and their
discrete approximations.
For a terminal datum $\varphi\in C^4(\mathcal X)$, we define the continuous backward
flow $\phi:[0,T]\times\mathcal X\to\mathbb R$ by
\begin{align}\label{eq:continuous-backward-test-flow}
\partial_t\phi=-\partial_{\theta\theta}\phi-\cos\theta\partial_{x_1}\phi-\sin\theta\partial_{x_2}\phi,
\qquad \phi(T)=\varphi,
\end{align}
and the discrete backward flow $\phi^h:[0,T]\to\mathbb R^{\mathcal G_h}$ by
\begin{align}\label{eq:discrete-backward-test-flow}
d\phi^h_{i,j}=\left[-\partial_{\theta\theta}^h\phi^h_{i,j}-Trans^-(\phi^h)_{i,j}\right]dt,
\quad \phi^h_{i,j}(T)=\mathcal{I}_h\varphi(i,j),
\end{align}
where
\begin{align*}
Trans^-(\phi^h)_{i,j}
=&I_{\{\cos(\theta_{j})>0\}}\cos\theta_{j}\frac{\phi^h_{i+e_1,j}-\phi^h_{i,j}}{h}
+I_{\{\cos \theta_{j}<0\}}\cos\theta_{j}\frac{\phi^h_{i,j}-\phi^h_{i-e_1,j}}{h}\\
&+I_{\{\sin(\theta_{j})>0\}}\sin\theta_{j}\frac{\phi^h_{i+e_2,j}-\phi^h_{i,j}}{h}
+I_{\{\sin \theta_{j}<0\}}\sin\theta_{j}\frac{\phi^h_{i,j}-\phi^h_{i-e_2,j}}{h}.
\end{align*}
Thus $\partial_{\theta\theta}^h+Trans^-=L_h$, and
$\partial_{\theta\theta}^h-Trans=L_h^*$, see
\eqref{eq:forward-discrete-generator}--\eqref{eq:backward-discrete-generator}.
We use the following two estimates in the weak-error analysis.

\begin{lemma}
\label{lem:continuous-backward-regularity}
Let $q\geq0$ be an integer and let the continuous backward flow $\phi$ solve
\eqref{eq:continuous-backward-test-flow} on $[0,T]$ with terminal datum
$\phi(T)=\varphi\in C^q(\mathcal X)$.  Then
\begin{equation}\label{eq:continuous-backward-regularity}
 \sup_{0\leq t\leq T}\|\phi(t)\|_{C^q(\mathcal X)}
 \leq C_{q,T}\|\phi(T)\|_{C^q(\mathcal X)}.
\end{equation}
\end{lemma}

\begin{proof}
Let $(X_s^{t,x,\theta},\Theta_s^{t,\theta})$ be the active Brownian motion starting
from $(x,\theta)$ at time $t$.  Thus
\begin{equation*}
 \Theta_s^{t,\theta}=\theta+\sqrt2(B_s-B_t),
 \qquad
 X_s^{t,x,\theta}=x+\int_t^s
 (\cos\Theta_r^{t,\theta},\sin\Theta_r^{t,\theta})\,dr.
\end{equation*}
The backward solution has the representation
\begin{equation}\label{eq:backward-stochastic-representation}
 \phi(t,x,\theta)=\mathbb E\phi(T,X_T^{t,x,\theta},
 \Theta_T^{t,\theta}).
\end{equation}
All spatial derivatives of the flow are constant.  Moreover,
\begin{equation*}
 \partial_\theta\Theta_s^{t,\theta}=1,
 \qquad
 \partial_\theta^m X_s^{t,x,\theta}
 =\int_t^s\partial_\theta^m(\cos\Theta_r^{t,\theta},
 \sin\Theta_r^{t,\theta})\,dr,
\end{equation*}
so every derivative of the flow of positive order is bounded by a constant depending
only on its order and $T$.  Differentiating \eqref{eq:backward-stochastic-representation}
under the expectation and applying the chain rule gives
\begin{equation*}
 \|\partial_x^\alpha\partial_\theta^m\phi(t)\|_{L^\infty(\mathcal X)}
 \leq C_{|\alpha|+m,T}\|\phi(T)\|_{C^{|\alpha|+m}(\mathcal X)}
\end{equation*}
uniformly in $t$.  This completes the proof of \eqref{eq:continuous-backward-regularity}.
\end{proof}

We now establish a priori estimates for the discrete backward flow.
\begin{lemma}
\label{lem:discrete-backward-stability}
Let the discrete backward flow $\phi^h$ solve \eqref{eq:discrete-backward-test-flow} on $[0,T]$. 
Then
\begin{multline}\label{eq:discrete-backward-stability}
 \sup_{0\leq t\leq T}\|\phi^h(t)\|_{L_h^\infty(\mathcal G_h)}
 +\sum_{k=1}^2\sup_{0\leq t\leq T}
 \|\nabla_{x_k}^h\phi^h(t)\|_{L_h^\infty(\mathcal G_h)}+\sup_{0\leq t\leq T}
 \|\partial_\theta^h\phi^h(t)\|_{L_h^\infty(\mathcal G_h)}\\
 \leq C_T\left(\|\phi^h(T)\|_{L_h^\infty(\mathcal G_h)}
 +\sum_{k=1}^2\|\nabla_{x_k}^h\phi^h(T)\|_{L_h^\infty(\mathcal G_h)}
 +\|\partial_\theta^h\phi^h(T)\|_{L_h^\infty(\mathcal G_h)}\right), 
\end{multline}
where the constant $C_T$ is independent of $h$.
Moreover, we have the energy estimate
\begin{equation}\label{eq:general-backward-energy}
\int_0^T\|\partial_\theta^h\phi^h(t)\|_{L_h^2(\mathcal G_h)}^2\,dt
 \leq\frac12\|\phi^h(T)\|_{L_h^2(\mathcal G_h)}^2.
\end{equation}
\end{lemma}

\begin{proof}
We reverse time by setting $u(s)=\phi^h(T-s)$, then $u$ solves the forward system
$\partial_su=L_hu$.  Expanding the differences in
\eqref{eq:backward-discrete-generator}, we obtain
\begin{align*}
 (L_hv)_{i,j}
 ={}&\frac{v_{i,j+1}+v_{i,j-1}}{h^2}
 +\frac{a_j^+}{h}v_{i+e_1,j}
 +\frac{-a_j^-}{h}v_{i-e_1,j}\\
 &+\frac{b_j^+}{h}v_{i+e_2,j}
 +\frac{-b_j^-}{h}v_{i-e_2,j}
 -\left(\frac2{h^2}+\frac{|a_j|+|b_j|}{h}\right)v_{i,j}.
\end{align*}
Since $a_j^+,b_j^+\geq0$ and $a_j^-,b_j^-\leq0$, all coefficients of neighbouring
grid values are non-negative.  These are precisely the possibly nonzero
off-diagonal entries of the matrix $L_h$.  Its diagonal entry is the negative sum
of these coefficients, so every row sums to zero and $L_h 1=0$. 
Choose
$\lambda\geq\max_{z\in\mathcal G_h}(-(L_h)_{zz})$, so that
$L_h+\lambda I$ has non-negative entries.  Its matrix semigroup is given by
\begin{equation*}
 P_h(s):=e^{sL_h}
 =e^{-\lambda s}\sum_{n=0}^\infty\frac{s^n}{n!}(L_h+\lambda I)^n.
\end{equation*}
Every entry of each matrix power $(L_h+\lambda I)^n$ is non-negative, since matrix
multiplication involves only sums of products of non-negative entries.  For every $s\geq0$,
all scalar coefficients in this convergent series are also non-negative.
Consequently, every entry of $P_h(s)$ is non-negative.  Moreover,
$L_h\mathbf1=0$ implies $P_h(s)\mathbf1=\mathbf1$, so the entries in each row of
$P_h(s)$ sum to one.  Since $u(s)=P_h(s)u(0)$,
\begin{equation*}
 |u(s,z)|\leq\sum_{y\in\mathcal G_h}(P_h(s))_{zy}|u(0,y)|
 \leq\|u(0)\|_{L_h^\infty(\mathcal G_h)}\sum_{y\in\mathcal G_h}(P_h(s))_{zy}
 =\|u(0)\|_{L_h^\infty(\mathcal G_h)}.
\end{equation*}
Taking the maximum over $z\in\mathcal G_h$ yields
\begin{equation}\label{eq:discrete-zero-order-contraction}
 \|u(s)\|_{L_h^\infty(\mathcal G_h)}\leq\|u(0)\|_{L_h^\infty(\mathcal G_h)}.
\end{equation}
Spatial differences commute with $L_h$, because the coefficients depend only on
$\theta$.  Applying \eqref{eq:discrete-zero-order-contraction} to
$\nabla_{x_k}^hu$ thus gives
\begin{equation}\label{eq:discrete-spatial-gradient-contraction}
 \|\nabla_{x_k}^hu(s)\|_{L_h^\infty(\mathcal G_h)}
 \leq\|\nabla_{x_k}^hu(0)\|_{L_h^\infty(\mathcal G_h)}.
\end{equation}

Set $w=\partial_\theta^hu$.  Taking the angular difference of the equation for $u$
gives
\begin{equation*}
 \partial_sw=L_h^{[1]}w+R,
\end{equation*}
where
\begin{align*}
 (L_h^{[1]}v)_{i,j}:=(\partial_\theta^{-h}\partial_\theta^hv)_{i,j}
 +a_{j+1}^+\nabla_{x_1}^hv_{i,j}+a_{j+1}^-\nabla_{x_1}^{-h}v_{i,j}+b_{j+1}^+\nabla_{x_2}^hv_{i,j}+b_{j+1}^-\nabla_{x_2}^{-h}v_{i,j},
\end{align*}
and
\begin{align*}
 R={}&(\partial_\theta^ha^+)\nabla_{x_1}^hu
 +(\partial_\theta^ha^-)\nabla_{x_1}^{-h}u
 +(\partial_\theta^hb^+)\nabla_{x_2}^hu
 +(\partial_\theta^hb^-)\nabla_{x_2}^{-h}u.
\end{align*}
The matrix $L_h^{[1]}$ also has non-negative off-diagonal entries and zero row sums.
The functions $(\cos\theta)^\pm$ and $(\sin\theta)^\pm$ are Lipschitz, so
$\partial_\theta^ha^+$, $\partial_\theta^ha^-$,
$\partial_\theta^hb^+$, and $\partial_\theta^hb^-$ in $R$ are bounded uniformly in $h$.  The
variation-of-constants formula, the $L^\infty$ contraction of the corresponding matrix
semigroup, and \eqref{eq:discrete-spatial-gradient-contraction} yield
\begin{equation*}
 \|w(s)\|_{L_h^\infty(\mathcal G_h)}
 \leq\|w(0)\|_{L_h^\infty(\mathcal G_h)}
 +Cs\sum_{k=1}^2\|\nabla_{x_k}^hu(0)\|_{L_h^\infty(\mathcal G_h)}.
\end{equation*}
Returning to the original time variable shows \eqref{eq:discrete-backward-stability}.
Finally, \eqref{eq:discrete-adjointness} and
\eqref{eq:drift-dissipativity} give
\begin{equation*}
 \frac12\frac{d}{ds}\|u(s)\|_{L_h^2(\mathcal G_h)}^2
 =\langle u(s),L_hu(s)\rangle_h
 =\langle u(s),L_h^*u(s)\rangle_h
 \leq-\|\partial_\theta^hu(s)\|_{L_h^2(\mathcal G_h)}^2.
\end{equation*}
Integrating over $[0,T]$, using $u(0)=\phi^h(T)$, and reversing
time proves \eqref{eq:general-backward-energy}.
\end{proof}

\section{Stochastic estimates and the negative part}
\label{sec:stochastic-estimates}

In this section, we prove Theorem \ref{thm:intro-negative}. To do this, 
we compare the discrete solution $F$ in \eqref{eq:discrete-VFP-DK} with the solution $\bar F$ of
\eqref{eq:discrete-meanfield}.  Its positive lower bound turns a negative value of
$F$ into a large deviation from $\bar F$, giving the non-negativity error needed
in Theorem~\ref{thm:intro-negative} and the weak-error estimate. Theorem \ref{thm:intro-negative} follows as part of Lemma \ref{lem:negative-part-estimate} below.

\begin{lemma}\label{lem:negative-part-estimate}
Let $F$ solve \eqref{eq:discrete-VFP-DK} with initial datum $F_{0,h}$ defined by
\eqref{eq:cell-average-initial-data}, and assume \eqref{eq:intro-initial-bounds}
and Assumption \ref{ass:scaling}.  Then, for every $B\geq1$,
\begin{align}\label{es-1}
\mathbb{P}\left[\sup_{\substack{i\in\Lambda_x,\ j\in\Lambda_\theta\\t\in[0,T]}}
|(F-\bar F)_{i,j}(t)|\geq B\frac{f_{0,\min}}{4}\right]
\leq C\exp\left(-\frac{f_{0,\min}B^{1/2}\sqrt{Nh^{3}}}
{Cf_{0,\max}^{1/2}}\right)+ C\exp(-cB^{1/4}h^{-1}).
\end{align}
Here $C,c>0$ are independent of $B$, $N$, and $h$.
For every $p\geq 1$, it follows that
\begin{align}
\mathbb{E}\left[\sup_{\substack{i\in\Lambda_x,\ j\in\Lambda_\theta\\t\in[0,T]}}
|(F-\bar F)_{i,j}(t)|^p\right]^{1/p}
&\leq C_p(f_{0,\min},f_{0,\max}),\label{es-2}
\end{align}
and
\begin{align}
\mathbb{E}\left[\sup_{\substack{i\in\Lambda_x,\ j\in\Lambda_\theta\\t\in[0,T]}}
|F_{i,j}(t)|^p\right]^{1/p}
&\leq C_p(f_{0,\min},f_{0,\max}).\label{es-3}
\end{align}
Here $C_p(f_{0,\min},f_{0,\max})$ is independent of $N,h,T$.
Moreover,
\begin{align}\label{es-4}
\mathbb{E}\left[\sup_{t\in[0,T]}\|F^-(t)\|_{L_h^2(\mathcal G_h)}^2\right]
\leq C(f_{0,\min},f_{0,\max})
\left[
\exp\left(-\frac{f_{0,\min}\sqrt{Nh^{3}}}{Cf_{0,\max}^{1/2}}\right)
+\exp(-ch^{-1})
\right].
\end{align}
\end{lemma}

\begin{proof}
By Lemma~\ref{lem-maximum},
\begin{equation}\label{eq:mean-bounds-negative-proof}
 f_{0,\min}\leq \bar F_k(t)\leq f_{0,\max},
 \qquad k\in\mathcal G_h,\quad 0\leq t\leq T.
\end{equation}
Fix a grid point $(i_0,j_0)$ and a deterministic terminal time $t_*\in(0,T]$.
Use the discrete backward equation \eqref{eq:discrete-backward-test-flow} on
$[0,t_*]$ with a grid Dirac terminal datum:
\begin{align}\label{backward_eqn}
d\phi_{i,j}=\left[-\partial_{\theta\theta}^h\phi_{i,j}-Trans^-(\phi)_{i,j}\right]dt,
\quad \phi_{i,j}(t_*)=\delta_{i_0=i,j_0=j}:=h^{-3}I_{\{i_0=i,j_0=j\}}.
\end{align}
Similarly, applying \eqref{eq:general-backward-energy} in
Lemma~\ref{lem:discrete-backward-stability} on $[0,t_*]$ with the grid Dirac
terminal datum in \eqref{backward_eqn}, we obtain
\begin{align}\label{energyes-testfunc}
\int^{t_*}_0\|\partial_{\theta}^h\phi\|_{L_h^2(\mathcal G_h)}^2ds
=h^3\int_0^{t_*}\sum_{i\in\Lambda_x}\sum_{j\in\Lambda_\theta}
|\partial_{\theta}^h\phi_{i,j}|^2ds
\leq \frac{1}{2}h^3\sum_{i\in\Lambda_x}\sum_{j\in\Lambda_\theta}
\phi_{i,j}(t_*)^2
\lesssim h^{-3}.
\end{align}
We test the equation for $F-\bar F$ against $\phi$ and set
$X_t=\langle F(t)-\bar F(t),\phi(t)\rangle_h$.
By \eqref{eq:discrete-adjointness} and the backward equation
\eqref{backward_eqn}, the linear drift terms cancel, so that
\begin{equation*}
 dX_t=\sqrt{\frac2N}\sum_{z\in\mathcal G_h}
 \langle\sqrt{F^+(t)}e_z,\partial_\theta^h\phi(t)\rangle_h\,d\beta_z(t).
\end{equation*}
This is the key forward--backward duality mechanism of \cite{CF23}.
Applying It\^o's formula for an
even integer $p\geq2$, we obtain
\begin{align*}
dX_t^p
=&\;pX_t^{p-1}
\langle \partial_{\theta\theta}^h(F-\bar F)
-Trans(F-\bar F),\phi\rangle_h\,dt\\
&+pX_t^{p-1}\langle F-\bar F,
-\partial_{\theta\theta}^h\phi-Trans^-(\phi)\rangle_h\,dt\\
&+p\sqrt{\frac2N}X_t^{p-1}\sum_{z\in\mathcal G_h}
\langle\sqrt{F^+}e_z,\partial_\theta^h\phi\rangle_h\,d\beta_z(t)\\
&+\frac{p(p-1)}N X_t^{p-2}
\langle F^+,|\partial_\theta^h\phi|^2\rangle_h\,dt\\
=&\;p\sqrt{\frac2N}X_t^{p-1}\sum_{z\in\mathcal G_h}
\langle\sqrt{F^+}e_z,\partial_\theta^h\phi\rangle_h\,d\beta_z(t)\\
&+\frac{p(p-1)}N X_t^{p-2}
\langle F^+,|\partial_\theta^h\phi|^2\rangle_h\,dt.
\end{align*}
Here, in the second equality, we used the discrete duality relation
\begin{equation*}
 \langle\partial_{\theta\theta}^h u-Trans(u),\phi\rangle_h
 =\langle u,\partial_{\theta\theta}^h\phi+Trans^-(\phi)\rangle_h,
\end{equation*}
so the two drift terms cancel.

For a given $B\geq1$, we define the stopping time
\begin{align*}
\tau:=\inf\left\{t>0:\sup_{\substack{i\in\Lambda_x\\j\in\Lambda_\theta}}|(F-\bar F)_{i,j}(t)|
\geq B\frac{f_{0,\min}}{2}\right\}.
\end{align*}
As usual, the infimum of the empty set is understood as $+\infty$.
Since the drift is linear, $\bar F$ solves the deterministic mean equation
\eqref{eq:discrete-meanfield}.
Taking expectations yields
\begin{align}\label{moment-inequality}
\mathbb{E}X_{t_*\wedge\tau}^p
\leq \frac{p(p-1)}N\mathbb E\int_0^{t_*\wedge\tau}
X_t^{p-2}\langle F^+,|\partial_{\theta}^h\phi|^2\rangle_h\,dt.
\end{align}

For the fixed-time estimate, on $[0,\tau]$,
\eqref{eq:mean-bounds-negative-proof} gives
\begin{equation}\label{eq:Fplus-before-tau}
 F_k^+(t)\leq \bar F_k(t)+|(F-\bar F)_k(t)|
 \leq f_{0,\max}+\frac{Bf_{0,\min}}{2}\leq \frac32Bf_{0,\max}.
\end{equation}
For an even integer $p\geq2$, put
\begin{equation*}
 A_p:=\mathbb E\sup_{0\leq s\leq t_*}|X_{s\wedge\tau}|^p.
\end{equation*}
Here the right-hand side of \eqref{moment-inequality} is bounded by
$Cp^2Bf_{0,\max}(Nh^3)^{-1}A_p^{(p-2)/p}$ and $(p/(p-1))^p\leq4$. Since $F(0)-\bar F(0)=0$, the stopped process $X_{s\wedge\tau}$ is a continuous martingale
starting from zero.  Combining \eqref{moment-inequality},
\eqref{eq:Fplus-before-tau}, H\"older's inequality, and
\eqref{energyes-testfunc}, and then using Doob's inequality gives
\begin{equation}\label{eq:fixed-time-even-moment}
 A_p^{1/p}\leq Cp\left(\frac{Bf_{0,\max}}{Nh^3}\right)^{1/2}.
\end{equation}
On
$\{t_*\leq\tau\}$,
$X_{t_*}=(F-\bar F)_{i_0,j_0}(t_*)$.  Chebyshev's inequality yields
\begin{equation*}
 \mathbb P\left(t_*\leq\tau,\ |(F-\bar F)_{i_0,j_0}(t_*)|\geq\frac{Bf_{0,\min}}{8}\right)
 \leq
 \left(\frac{Cpf_{0,\max}^{1/2}}
 {f_{0,\min}B^{1/2}\sqrt{Nh^{3}}}\right)^p.
\end{equation*}
Optimizing over even $p$ as in \cite[Proposition~13, Step~2]{CF23}, we have 
\begin{equation}\label{eq:fixed-time-tail}
 \mathbb P\left(t_*\leq\tau,\ |(F-\bar F)_{i_0,j_0}(t_*)|\geq\frac{Bf_{0,\min}}{8}\right)
 \leq C\exp\left(-\frac{f_{0,\min}B^{1/2}\sqrt{Nh^{3}}}
 {Cf_{0,\max}^{1/2}}\right).
\end{equation}
Since $t_*\in(0,T]$ and $(i_0,j_0)$ were arbitrary,
\eqref{eq:fixed-time-tail} holds at every grid point and every deterministic time
in $[0,T]$, the case of time zero being immediate.

Fix a sufficiently large numerical constant $\beta\geq3$, independently of $B,N,h,T$.
Choose a numerical constant $c_0\in(0,1)$, depending only on the
stencil constant in \eqref{eq:correct-Lhq-local-bound}, sufficiently small as specified
below.  Set $\delta=c_0h^\beta$ and $L=\lceil T/\delta\rceil$, and let
$t_n=\min\{n\delta,T\}$ for $0\leq n\leq L$.  Since $h\in(0,1)$,
\begin{equation*}
 L+1\leq \frac{T}{c_0h^\beta}+2
 \leq C(1+T)h^{-\beta},
 \qquad \#\mathcal G_h=\left(\frac{2\pi}{h}\right)^3.
\end{equation*}
Applying the union bound and then \eqref{eq:fixed-time-tail} at each deterministic
time $t_n$ and grid point $k$ gives
\begin{align}\label{eq:grid-time-tail-before-absorption}
 \mathbb P\left(\max_{\substack{k\in\mathcal G_h\\n\in\{0,\ldots,L\}\\t_n\leq\tau}}|(F-\bar F)_k(t_n)|
 \geq\frac{Bf_{0,\min}}{8}\right)&=\mathbb P\left(\bigcup_{k\in\mathcal G_h}\bigcup_{n=0}^L
 \left\{t_n\leq\tau,\ |(F-\bar F)_k(t_n)|
 \geq\frac{Bf_{0,\min}}{8}\right\}\right)\notag\\
 &\leq\sum_{k\in\mathcal G_h}\sum_{n=0}^L
 \mathbb P\left(t_n\leq\tau,\ |(F-\bar F)_k(t_n)|
 \geq\frac{Bf_{0,\min}}{8}\right)\notag\\
 &\leq C(L+1)\#\mathcal G_h
 \exp\left(-\frac{f_{0,\min}B^{1/2}N^{1/2}h^{3/2}}
 {Cf_{0,\max}^{1/2}}\right)\notag\\
 &\leq C(1+T)h^{-\beta-3}
 \exp\left(-\frac{f_{0,\min}B^{1/2}N^{1/2}h^{3/2}}
 {Cf_{0,\max}^{1/2}}\right).
\end{align}

To pass from the time grid to the whole interval, for
$k\in\mathcal G_h$, let $q_k(\ell)=h^{-3}I_{\{\ell=k\}}$, so that
$\langle v,q_k\rangle_h=v_k$.  For $k=( x_i,\theta_j)$, the
discrete forward operator \eqref{eq:forward-discrete-generator} expands as
\begin{align*}
 (L_h^*v)_{i,j}
 ={}&\frac{v_{i,j+1}+v_{i,j-1}}{h^2}
 +\frac{a_j^+v_{i-e_1,j}-a_j^-v_{i+e_1,j}}h
 +\frac{b_j^+v_{i-e_2,j}-b_j^-v_{i+e_2,j}}h\\
 &-\left(\frac2{h^2}+\frac{|a_j|+|b_j|}h\right)v_{i,j}.
\end{align*}
For $k=( x_i,\theta_j)\in\mathcal G_h$, let
$\mathcal N(k)\subset\mathcal G_h$ consist of the central point $k$ and its six
nearest neighbours: the two angular neighbours $( x_i,\theta_{j\pm1})$
and the four spatial neighbours $(\mathbf x_{i\pm e_r},\theta_j)$, $r\in\{1,2\}$,
with all indices interpreted periodically.  Discrete adjointness,
$|a_j|,|b_j|\leq1$, and the triangle inequality give
\begin{equation}\label{eq:correct-Lhq-local-bound}
 |\langle v,L_hq_k\rangle_h|
 =|(L_h^*v)_k|
 \leq C(h^{-2}+h^{-1})
 \sum_{\ell\in\mathcal N(k)}|v_\ell|
 \leq Ch^{-2}\sum_{\ell\in\mathcal N(k)}|v_\ell|,
\end{equation}
where the last inequality uses $h\in(0,1)$.  

For $0\leq n<L$ and $t\in[t_n,t_{n+1}]$, subtracting
\eqref{eq:discrete-meanfield} from \eqref{eq:discrete-VFP-DK}, testing with $q_k$,
and stopping at $\tau$ gives
\begin{align}\label{eq:stopped-coordinate-increment}
 (F-\bar F)_k(t\wedge\tau)-(F-\bar F)_k(t_n\wedge\tau)
 ={}&\int_{t_n}^{t}I_{\{s\leq\tau\}}
 \langle F(s)-\bar F(s),L_hq_k\rangle_h\,ds\nonumber\\
 &+\sqrt{\frac2N}\sum_{z\in\mathcal G_h}
 \int_{t_n}^{t}I_{\{s\leq\tau\}}
 \langle\mathcal B_{h,z}(F(s)),q_k\rangle_h\,d\beta_z(s).
\end{align}
By the definition of $\tau$, continuity, and $\#\mathcal N(k)=7$, we have
\begin{equation*}
 \sum_{\ell\in\mathcal N(k)}|(F-\bar F)_\ell(s)|
 \leq7\max_{\ell\in\mathcal G_h}|(F-\bar F)_\ell(s)|
 \leq\frac72Bf_{0,\min},\qquad 0\leq s\leq T\wedge\tau.
\end{equation*}
Combining this bound with \eqref{eq:correct-Lhq-local-bound} and
$t_{n+1}-t_n\leq c_0h^\beta$ gives for the drift integral in
\eqref{eq:stopped-coordinate-increment}
\begin{equation}\label{eq:stopped-coordinate-drift}
 \sup_{t_n\leq t\leq t_{n+1}}
 \left|\int_{t_n}^{t}I_{\{s\leq\tau\}}
 \langle F(s)-\bar F(s),L_hq_k\rangle_h\,ds\right|
 \leq Cc_0Bf_{0,\min} h^{\beta-2}.
\end{equation}
For the martingale part in \eqref{eq:stopped-coordinate-increment}, let $e_\theta$ denote one step in the angular grid
direction.  Since $q_k(\ell)=h^{-3}I_{\{\ell=k\}}$, we have
\begin{equation*}
 (\partial_\theta^hq_k)(\ell)
 =\frac{q_k(\ell+e_\theta)-q_k(\ell)}h
 =h^{-4}\big(I_{\{\ell=k-e_\theta\}}-I_{\{\ell=k\}}\big),
 \qquad \ell\in\mathcal G_h.
\end{equation*}
The two indicated grid points are distinct.  Thus, by
\eqref{eq:discrete-carre-du-champ} and \eqref{eq:Fplus-before-tau}, on $[0,T\wedge\tau]$, we have that 
\begin{align*}
 \sum_{z\in\mathcal G_h}|\langle\mathcal B_{h,z}(F),q_k\rangle_h|^2
 &=\langle F^+,|\partial_\theta^hq_k|^2\rangle_h\\
 &=h^3\sum_{\ell\in\mathcal G_h}F_\ell^+h^{-8}
 \big(I_{\{\ell=k-e_\theta\}}+I_{\{\ell=k\}}\big)\\
 &=h^{-5}\big(F_k^++F_{k-e_\theta}^+\big)
 \leq3Bf_{0,\max}h^{-5}.
\end{align*}
For every $p\geq2$, it follows from the Burkholder--Davis--Gundy inequality that
\begin{align}\label{eq:stopped-increment-BDG}
 &\left\|I_{\{t_n\leq\tau\}}
 \sup_{t_n\leq t\leq t_{n+1}}
 \left|\sqrt{\frac2N}\sum_{z\in\mathcal G_h}\int_{t_n}^{t}
 I_{\{s\leq\tau\}}\langle\mathcal B_{h,z}(F(s)),q_k\rangle_h\,d\beta_z(s)
 \right|\right\|_{L^p(\Omega)}\nonumber\\
 &\leq C \sqrt p
 \left(\frac{Bf_{0,\max}}{N}\right)^{1/2}h^{(\beta-5)/2}.
\end{align}
The indicator $I_{\{t_n\leq\tau\}}$ restricts to the event used below;
if $t_n>\tau$, the stopped stochastic integral is already zero.
For \eqref{eq:stopped-coordinate-drift}, choose $c_0$ so that $Cc_0\leq1/16$.  Since $0<h<1$ and $\beta>2$, the right-hand
side of \eqref{eq:stopped-coordinate-drift} is then at most $Bf_{0,\min}/16$ for every
admissible mesh.  Hence, on $\{t_n\leq\tau\}$, an increment in
\eqref{eq:stopped-coordinate-increment} of size at least $Bf_{0,\min}/8$
requires the martingale term to have size at least $Bf_{0,\min}/16$.
By Chebyshev's inequality and \eqref{eq:stopped-increment-BDG}, for every even
integer $p\geq2$,
\begin{align*}
 &\mathbb P\left(t_n\leq\tau,\
 \sup_{t_n\leq t\leq t_{n+1}}
 \left|\sqrt{\frac2N}\sum_{z\in\mathcal G_h}\int_{t_n}^{t}
 I_{\{s\leq\tau\}}\langle\mathcal B_{h,z}(F(s)),q_k\rangle_h\,d\beta_z(s)
 \right|\geq\frac{Bf_{0,\min}}{16}\right)\\
 &\leq
 \left(\frac{C_1\sqrt p\,f_{0,\max}^{1/2}}
 {B^{1/2}f_{0,\min}N^{1/2}}h^{(\beta-5)/2}\right)^p,
\end{align*}
where $C_1\geq1$ is independent of $p,B,N$, and $h$. 
If
$Bf_{0,\min}^2Nh^{5-\beta}\geq16C_1^2f_{0,\max}$, choose
\begin{equation*}
 p=2\left\lfloor
 \frac{Bf_{0,\min}^2Nh^{5-\beta}}{8C_1^2f_{0,\max}}
 \right\rfloor.
\end{equation*}
Using $x/2\leq\lfloor x\rfloor\leq x$ for $x\geq2$, we obtain
\begin{equation*}
 \frac{Bf_{0,\min}^2Nh^{5-\beta}}{8C_1^2f_{0,\max}}
 \leq p\leq
 \frac{Bf_{0,\min}^2Nh^{5-\beta}}{4C_1^2f_{0,\max}}.
\end{equation*}
In particular, $p$ is an even integer with $p\geq4$, and the upper bound on $p$ gives
\begin{equation*}
 \frac{C_1\sqrt p\,f_{0,\max}^{1/2}}
 {B^{1/2}f_{0,\min}N^{1/2}}h^{(\beta-5)/2}
 =\left(\frac{C_1^2p f_{0,\max}}
 {Bf_{0,\min}^2Nh^{5-\beta}}\right)^{1/2}
 \leq\frac12.
\end{equation*}
The preceding probability estimate and the lower bound on $p$ therefore yield
\begin{align*}
 \left(\frac{C_1\sqrt p\,f_{0,\max}^{1/2}}
 {B^{1/2}f_{0,\min}N^{1/2}}h^{(\beta-5)/2}\right)^p
 \leq2^{-p}=\exp(-p\log2)\leq\exp\left(-\frac{(\log2)Bf_{0,\min}^2Nh^{5-\beta}}
 {8C_1^2f_{0,\max}}\right).
\end{align*}
If instead $Bf_{0,\min}^2Nh^{5-\beta}<16C_1^2f_{0,\max}$, we deduce
\begin{equation*}
 1\leq4\exp\left(-\frac{(\log2)Bf_{0,\min}^2Nh^{5-\beta}}
 {8C_1^2f_{0,\max}}\right).
\end{equation*}
Combining these two cases, we obtain
\begin{align}\label{eq:one-interval-increment-tail}
 \mathbb P\left(t_n\leq\tau,\
 \sup_{t_n\leq t\leq t_{n+1}}
 |(F-\bar F)_k(t\wedge\tau)-(F-\bar F)_k(t_n)|\geq\frac{Bf_{0,\min}}{8}\right)\leq C\exp\left(-\frac{cBf_{0,\min}^2}{f_{0,\max}}Nh^{5-\beta}\right).
\end{align}
A union bound over all $k$ and $n$ yields
\begin{align}\label{eq:all-increments-before-absorption}
 &\mathbb P\left(\max_{\substack{k\in\mathcal G_h\\n\in\{0,\ldots,L-1\}\\t_n\leq\tau}}
 \sup_{t_n\leq t\leq t_{n+1}}
 |(F-\bar F)_k(t\wedge\tau)-(F-\bar F)_k(t_n)|\geq\frac{Bf_{0,\min}}{8}\right)\nonumber\\
 &\leq C(1+T)h^{-\beta-3}
 \exp\left(-\frac{cBf_{0,\min}^2}{f_{0,\max}}Nh^{5-\beta}\right).
\end{align}

We now absorb the polynomial prefactors in
\eqref{eq:grid-time-tail-before-absorption} and
\eqref{eq:all-increments-before-absorption}, treating these two estimates separately.
We first consider \eqref{eq:grid-time-tail-before-absorption}.
It follows from Assumption~\ref{ass:scaling} that
\begin{align*}
 N^{1/2}h^{3/2}&\geq C_*^{3/2}|\log N|(1+T)^{3/2}
 \end{align*}
and
\begin{align*}
 h^{-1}&\leq C_*^{-1}N^{1/3}|\log N|^{-2/3}(1+T)^{-1}
 \leq C_*^{-1}N^{1/3},
\end{align*}
where the last inequality uses $N\geq3$  Assumption~\ref{ass:scaling}
and $T\geq0$.
Taking $C_*\geq1$, \eqref{eq:intro-scaling} and $h<1$ also give
\begin{equation*}
 1+T\leq C_*^{-1}hN^{1/3}|\log N|^{-2/3}\leq N^{1/3}.
\end{equation*}
Together with $h^{-1}\leq N^{1/3}$ from the preceding scaling bound
and $C_*\geq1$, this implies
\begin{equation}\label{eq:polynomial-prefactor-bound}
 (1+T)h^{-\beta-3}\leq N^{(\beta+4)/3}
 =\exp\left(\frac{\beta+4}{3}\log N\right).
\end{equation}
Let $C$ denote the constant in the exponent of
\eqref{eq:grid-time-tail-before-absorption}.  Increasing $C_*$ if necessary,
we may assume that
\begin{equation*}
 \frac{f_{0,\min}C_*^{3/2}}{Cf_{0,\max}^{1/2}}
 \geq\frac{2(\beta+4)}3.
\end{equation*}
Since $B\geq1$, $(1+T)^{3/2}\geq1$, and
$N^{1/2}h^{3/2}\geq C_*^{3/2}|\log N|(1+T)^{3/2}$, we then have
\begin{equation*}
 \frac{f_{0,\min}B^{1/2}N^{1/2}h^{3/2}}{2Cf_{0,\max}^{1/2}}
 \geq\frac{f_{0,\min}C_*^{3/2}}{2Cf_{0,\max}^{1/2}}\log N
 \geq\frac{\beta+4}{3}\log N.
\end{equation*}
Consequently, by \eqref{eq:polynomial-prefactor-bound},
\begin{equation*}
 (1+T)h^{-\beta-3}
 \leq\exp\left(\frac{f_{0,\min}B^{1/2}N^{1/2}h^{3/2}}
 {2Cf_{0,\max}^{1/2}}\right).
\end{equation*}
Multiplying by the original exponential factor on the right-hand side
of \eqref{eq:grid-time-tail-before-absorption} yields, with $C'=2C$,
\begin{align}\label{eq:grid-time-tail}
 C(1+T)h^{-\beta-3}
 \exp\left(-\frac{f_{0,\min}B^{1/2}N^{1/2}h^{3/2}}{Cf_{0,\max}^{1/2}}\right)
 \leq C\exp\left(-\frac{f_{0,\min}B^{1/2}N^{1/2}h^{3/2}}{C'f_{0,\max}^{1/2}}\right).
\end{align}
We next consider \eqref{eq:all-increments-before-absorption}.
By \eqref{eq:intro-scaling}, $\beta\geq3$, and $h<1$,
\begin{equation}\label{eq:increment-exponent-lower-bound}
 Nh^{5-\beta}=(Nh^3)h^{2-\beta}
 \geq C_*^3|\log N|^2(1+T)^3h^{2-\beta}
 \geq C_*^3|\log N|^2h^{-1}.
\end{equation}
Increasing $C_*$ if necessary, and using $B\geq1$ and $N\geq3$, gives
\begin{align*}
 \frac{cBf_{0,\min}^2}{2f_{0,\max}}Nh^{5-\beta}
 \geq\frac{cf_{0,\min}^2C_*^3\log3}{2f_{0,\max}}\log N\geq\frac{\beta+4}{3}\log N
 \geq\log\big((1+T)h^{-\beta-3}\big).
\end{align*}
Here the last inequality follows from \eqref{eq:polynomial-prefactor-bound}.
The same lower bound \eqref{eq:increment-exponent-lower-bound} on $Nh^{5-\beta}$ also yields
\begin{equation*}
 \frac{cBf_{0,\min}^2}{2f_{0,\max}}Nh^{5-\beta}
 \geq\frac{cf_{0,\min}^2C_*^3(\log3)^2}{2f_{0,\max}}B^{1/4}h^{-1}
 =:c'B^{1/4}h^{-1}.
\end{equation*}
Combining the above estimates, we obtain
\begin{align}\label{eq:increment-prefactor-absorption}
 C(1+T)h^{-\beta-3}
 \exp\left(-\frac{cBf_{0,\min}^2}{f_{0,\max}}Nh^{5-\beta}\right)
 \leq &C\exp \log ((1+T)h^{-\beta-3})
 \exp\left(-\frac{cBf_{0,\min}^2}{f_{0,\max}}Nh^{5-\beta}\right)\notag\\
 \leq &C\exp \left(\frac{cBf_{0,\min}^2}{2f_{0,\max}}Nh^{5-\beta}\right)
 \exp\left(-\frac{cBf_{0,\min}^2}{f_{0,\max}}Nh^{5-\beta}\right)\notag\\
 \leq &C
 \exp\left(-\frac{cBf_{0,\min}^2}{2f_{0,\max}}Nh^{5-\beta}\right)\notag\\
 \leq &C\exp(-c'B^{1/4}h^{-1}).
\end{align}
Let
\begin{equation*}
 \sigma:=\inf\left\{t>0:\max_{k\in\mathcal G_h}|(F-\bar F)_k(t)|\geq\frac{Bf_{0,\min}}{4}\right\}, 
\end{equation*}
with convention $\inf\varnothing=+\infty$ again. On $\{\sigma\leq T\}$, continuity and $F(0)-\bar F(0)=0$ give
$\sigma\leq\tau$ and a grid point $k_*\in\mathcal G_h$ such that
\begin{equation*}
 |(F-\bar F)_{k_*}(\sigma)|=\frac{Bf_{0,\min}}4.
\end{equation*}
If $\sigma<T$, choose $n\in\{0,\ldots,L-1\}$ with
$t_n\leq\sigma<t_{n+1}$.  Since $t_n\leq\sigma\leq\tau$, the triangle inequality gives
\begin{align*}
 \frac{Bf_{0,\min}}4
 &\leq |(F-\bar F)_{k_*}(t_n)|
 +|(F-\bar F)_{k_*}(\sigma\wedge\tau)-(F-\bar F)_{k_*}(t_n)|\\
 &\leq \max_{k\in\mathcal G_h}|(F-\bar F)_k(t_n)|
 +\max_{k\in\mathcal G_h}\sup_{t_n\leq t\leq t_{n+1}}
 |(F-\bar F)_k(t\wedge\tau)-(F-\bar F)_k(t_n)|.
\end{align*}
At least one of the last two terms is therefore at least $Bf_{0,\min}/8$.
If $\sigma=T$, then $t_L=T\leq\tau$ and
$\max_{k\in\mathcal G_h}|(F-\bar F)_k(t_L)|=Bf_{0,\min}/4$,
so this case is included in the time-grid event as well.  The union bound now yields
\begin{align*}
 \mathbb P(\sigma\leq T)
 &\leq\mathbb P\left(
 \max_{\substack{k\in\mathcal G_h\\n\in\{0,\ldots,L\}\\t_n\leq\tau}}
 |(F-\bar F)_k(t_n)|\geq\frac{Bf_{0,\min}}8\right)\\
 &\quad+\mathbb P\left(
 \max_{\substack{k\in\mathcal G_h\\n\in\{0,\ldots,L-1\}\\t_n\leq\tau}}
 \sup_{t_n\leq t\leq t_{n+1}}
 |(F-\bar F)_k(t\wedge\tau)-(F-\bar F)_k(t_n)|
 \geq\frac{Bf_{0,\min}}8\right)\\
 &\leq C\exp\left(-\frac{f_{0,\min}B^{1/2}N^{1/2}h^{3/2}}
 {C'f_{0,\max}^{1/2}}\right)+C\exp(-c'B^{1/4}h^{-1}).
\end{align*}
Here the two probabilities are bounded by
\eqref{eq:grid-time-tail-before-absorption} and
\eqref{eq:all-increments-before-absorption}, respectively, with their prefactors
absorbed by \eqref{eq:grid-time-tail} and \eqref{eq:increment-prefactor-absorption}.
Finally, continuity gives
\begin{equation*}
 \left\{\sup_{0\leq t\leq T}\max_{k\in\mathcal G_h}|(F-\bar F)_k(t)|
 \geq\frac{Bf_{0,\min}}4\right\}=\{\sigma\leq T\},
\end{equation*}
which proves \eqref{es-1}.

For the moment bounds, set
\begin{equation*}
 Z:=\sup_{k\in\mathcal G_h,\,0\leq t\leq T}|(F-\bar F)_k(t)|.
\end{equation*}
By \eqref{eq:intro-scaling}, $N\geq3$, and $h<1$,
\begin{equation*}
 \frac{f_{0,\min}N^{1/2}h^{3/2}}{Cf_{0,\max}^{1/2}}
 \geq\frac{f_{0,\min}C_*^{3/2}\log3}{Cf_{0,\max}^{1/2}}>0,
 \qquad ch^{-1}\geq c>0.
\end{equation*}
For $r\geq f_{0,\min}/4$, applying \eqref{es-1} with $B=4r/f_{0,\min}$ gives
\begin{equation*}
 \mathbb P(Z\geq r)
 \leq C\exp(-c(r/f_{0,\min})^{1/2})+C\exp(-c(r/f_{0,\min})^{1/4}).
\end{equation*}
For each fixed $p\geq1$, the identity
$\mathbb EZ^p=p\int_0^\infty r^{p-1}\mathbb P(Z\geq r)\,dr$
and the integrability of the preceding tail bound give
\begin{equation*}
 (\mathbb EZ^p)^{1/p}\leq C_p(f_{0,\min},f_{0,\max}).
\end{equation*}
This completes the proof of \eqref{es-2}. Also, \eqref{es-3} follows from the triangle inequality and
$\|\bar F\|_{L_h^\infty(\mathcal G_h)}\leq f_{0,\max}$.

If $F_k(t)<0$, then $(F-\bar F)_k(t)\leq-f_{0,\min}$ and $F_k^-(t)\leq|(F-\bar F)_k(t)|$.  Since the total
volume of the periodic grid is independent of $h$,
\begin{equation*}
 \sup_{0\leq t\leq T}\|F^-(t)\|_{L_h^2(\mathcal G_h)}^2
 \leq C Z^2 I_{\{Z\geq f_{0,\min}\}}.
\end{equation*}
The Cauchy--Schwarz inequality, \eqref{es-2} with $p=4$, and \eqref{es-1} with $B=4$ yield
\begin{align*}
 \mathbb E\sup_{0\leq t\leq T}\|F^-(t)\|_{L_h^2(\mathcal G_h)}^2
 &\leq C(\mathbb EZ^4)^{1/2}\mathbb P(Z\geq f_{0,\min})^{1/2}\\
 &\leq C(f_{0,\min},f_{0,\max})\left[
 \exp\left(-\frac{f_{0,\min}N^{1/2}h^{3/2}}{Cf_{0,\max}^{1/2}}\right)
 +\exp(-ch^{-1})\right],
\end{align*}
which is \eqref{es-4} after changing the constants.
\end{proof}

\section{Weak-error analysis}\label{sec:weak-error}

In this section, we prove Theorem \ref{thm:intro-main}. In order to do this, we need to introduce and prove several auxiliary results. We will use the continuous and discrete backward test-function flows
\eqref{eq:continuous-backward-test-flow} and \eqref{eq:discrete-backward-test-flow}
introduced in Section~\ref{sec:deterministic-estimates}.

\begin{lemma}\label{lem:test-flow-consistency}
Let $\phi_1\in C^4(\mathcal X)$ be a terminal test function, and let
$\phi$ solve the continuous backward equation
\eqref{eq:continuous-backward-test-flow} on $[0,T]$ with terminal value
$\phi(T)=\phi_1$.  Let $\phi^h$ solve the upwind backward equation
\eqref{eq:discrete-backward-test-flow} with terminal value
$\phi^h_{i,j}(T)=\mathcal I_h\phi_1(i,j)$ at each grid point $(i,j)$.
Then, for every $t\in[0,T]$,
\begin{align}
\|\mathcal I_h\phi(t)-\phi^h(t)\|_{L_h^2(\mathcal G_h)}
&\le C_T \|\phi_1\|_{C^4(\mathcal X)}\,h, \label{lem53:eq:L2}
\end{align}
and
\begin{align}
\left(\int_t^T
\|\mathcal I_h\partial_\theta\phi(s)-\partial_{\theta}^h\phi^h(s)\|_{L_h^2(\mathcal G_h)}^2\,ds\right)^{1/2}
&\le C_T \|\phi_1\|_{C^4(\mathcal X)}\,h. \label{lem53:eq:grad}
\end{align}
Moreover, if $\phi^\ell$ and $\phi^{\ell,h}$ are the corresponding continuous and
discrete backward flows with terminal data $\phi_\ell\in C^4(\mathcal X)$, $\ell=1,2$, then
\begin{align}
\int_0^T
\left\|
\partial_\theta^h\phi^{1,h}\,\partial_\theta^h\phi^{2,h}
-\mathcal I_h\big(\partial_\theta\phi^1\,\partial_\theta\phi^2\big)
\right\|_{L_h^2(\mathcal G_h)}\,ds
\le C_T\|\phi_1\|_{C^4(\mathcal X)}\|\phi_2\|_{C^4(\mathcal X)}\,h , \label{lem53:eq:product}
\end{align}
where the constant $C_T$ depends only on $T$ and the dimension, and is independent of $h$.
\end{lemma}
\begin{proof}
We
write the continuous solution on the grid as
$\phi_I:=\mathcal I_h\phi$.  Since \eqref{eq:continuous-backward-test-flow} gives
\begin{equation*}
\partial_t\phi=-\partial_{\theta\theta}\phi
-\cos\theta\,\partial_{x_1}\phi
-\sin\theta\,\partial_{x_2}\phi,
\end{equation*}
the restriction $\phi_I$ solves
\begin{align}
\partial_t(\phi_I)_{i,j}
=-\partial_{\theta\theta}^h(\phi_I)_{i,j}
-Trans^-(\phi_I)_{i,j}+R^h_{i,j},\label{lem53:eq:restricted}
\end{align}
where the local consistency error is
\begin{align}\label{eq:local-consistency-error}
R^h_{i,j}
=&\,
\big(\partial_{\theta\theta}^h\phi_I-\mathcal I_h\partial_{\theta\theta}\phi\big)_{i,j}
\;+\;
\big(Trans^-(\phi_I)
-\mathcal I_h(\cos\theta\,\partial_{x_1}\phi+\sin\theta\,\partial_{x_2}\phi)\big)_{i,j}.
\end{align}
We now show that
\begin{align}\label{taylor-expansion}
\big|\partial_{\theta\theta}^h\phi_I-\mathcal I_h\partial_{\theta\theta}\phi\big|
\le C h^2\|\partial_\theta^4\phi\|_{L^\infty(\mathcal X)}.
\end{align}
To verify this estimate, fix a grid point $(x_i,\theta_j)$ and write
$\phi_{i,j}=\phi(x_i,\theta_j)$.  The centered second difference is
\begin{align*}
\big(\partial_{\theta\theta}^h\phi_I\big)_{i,j}
=\frac{\phi(x_i,\theta_j+h)-2\phi(x_i,\theta_j)
+\phi(x_i,\theta_j-h)}{h^2}.
\end{align*}
By Taylor's formula in the $\theta$ variable, there exist
$\eta_+,\eta_-\in(0,1)$ such that
\begin{align*}
\phi(x_i,\theta_j+h)
&=\phi_{i,j}
+h\partial_\theta\phi(x_i,\theta_j)
+\frac{h^2}{2}\partial_{\theta\theta}\phi(x_i,\theta_j)
+\frac{h^3}{6}\partial_\theta^3\phi(x_i,\theta_j)
+\frac{h^4}{24}\partial_\theta^4\phi(x_i,\theta_j+\eta_+h),\\
\phi(x_i,\theta_j-h)
&=\phi_{i,j}
-h\partial_\theta\phi(x_i,\theta_j)
+\frac{h^2}{2}\partial_{\theta\theta}\phi(x_i,\theta_j)
-\frac{h^3}{6}\partial_\theta^3\phi(x_i,\theta_j)
+\frac{h^4}{24}\partial_\theta^4\phi(x_i,\theta_j-\eta_-h).
\end{align*}
Adding the two identities cancels the odd-order terms and gives
\begin{align*}
\big(\partial_{\theta\theta}^h\phi_I\big)_{i,j}
-\big(\mathcal I_h\partial_{\theta\theta}\phi\big)_{i,j}
=\frac{h^2}{24}
\left[
\partial_\theta^4\phi(x_i,\theta_j+\eta_+h)
+\partial_\theta^4\phi(x_i,\theta_j-\eta_-h)
\right],
\end{align*}
which implies \eqref{taylor-expansion} uniformly in $(i,j)$.

Next, at the grid point $(x_i,\theta_j)$, we claim that 
\begin{align}\label{transport-error}
&Trans^-(\phi_I)_{i,j}
-\big(\cos\theta_j\,\partial_{x_1}\phi+\sin\theta_j\,\partial_{x_2}\phi\big)(x_i,\theta_j)\notag\\
&=
\frac{h}{2}|\cos\theta_j|\,\partial_{x_1x_1}\phi(x_i,\theta_j)
\;+\;
\frac{h}{2}|\sin\theta_j|\,\partial_{x_2x_2}\phi(x_i,\theta_j)
\;+\;
O\!\left(h^2\|\phi\|_{C^3(\mathcal X)}\right).
\end{align}
In the following, we give a detailed proof of \eqref{transport-error}.  For a smooth function $\psi$ on the one-dimensional
periodic grid and a real number $a$, define the upwind difference
\begin{align*}
D_a^-\psi(x_i)
:=I_{\{a>0\}}a\,\frac{\psi(x_i+h)-\psi(x_i)}{h}
+I_{\{a<0\}}a\,\frac{\psi(x_i)-\psi(x_i-h)}{h}.
\end{align*}
If $a>0$, Taylor's formula gives
\begin{align*}
a\,\frac{\psi(x_i+h)-\psi(x_i)}{h}
=a\partial_x\psi(x_i)
+\frac{h}{2}a\partial_{xx}\psi(x_i)
+O\!\left(h^2|a|\|\psi\|_{C^3(\mathbb T)}\right).
\end{align*}
If $a<0$, then
\begin{align*}
a\,\frac{\psi(x_i)-\psi(x_i-h)}{h}
=a\partial_x\psi(x_i)
-\frac{h}{2}a\partial_{xx}\psi(x_i)
+O\!\left(h^2|a|\|\psi\|_{C^3(\mathbb T)}\right).
\end{align*}
Since $a=|a|$ in the first case and $-a=|a|$ in the second case, both
cases can be written as
\begin{align*}
D_a^-\psi(x_i)
=a\partial_x\psi(x_i)
+\frac{h}{2}|a|\partial_{xx}\psi(x_i)
+O\!\left(h^2|a|\|\psi\|_{C^3(\mathbb T)}\right).
\end{align*}
Applying this identity with $a=\cos\theta_j$ and
$\psi(x_1)=\phi(x_1,x_{2,i},\theta_j)$ gives the $x_1$ contribution,
while applying it with $a=\sin\theta_j$ and
$\psi(x_2)=\phi(x_{1,i},x_2,\theta_j)$ gives the $x_2$ contribution.
Adding the two estimates and using $|\cos\theta_j|+|\sin\theta_j|\le2$
proves \eqref{transport-error}.
Combining \eqref{taylor-expansion} and \eqref{transport-error} in
\eqref{eq:local-consistency-error}, and using $h<1$, gives
\begin{align}
\sup_{s\in[0,T]}\|R^h(s)\|_{L_h^2(\mathcal G_h)}
\le C_T\|\phi_1\|_{C^4(\mathcal X)}\,h, \label{lem53:eq:R}
\end{align}
where we used the standard $C^4$ estimate \eqref{eq:continuous-backward-regularity} for the smooth backward Kolmogorov equation.

We next prove \eqref{lem53:eq:L2} by an energy estimate.
Set $e:=\phi_I-\phi^h$.  Since $e(T)=0$, subtracting the two backward equations gives
\begin{align*}
\partial_t e=-\partial_{\theta\theta}^h e-Trans^-(e)+R^h .
\end{align*}
Multiplying by $e$, summing with weight $h^3$, and integrating from $t$ to $T$, we obtain
\begin{align}
\frac12\|e(t)\|_{L_h^2(\mathcal G_h)}^2
\;+\;
\int_t^T\|\partial_\theta^h e(s)\|_{L_h^2(\mathcal G_h)}^2\,ds
\;+\;
\mathcal D_{\rm up}(e;t,T)
=-\int_t^T\langle e(s),R^h(s)\rangle_h\,ds, \label{lem53:eq:energy}
\end{align}
where the upwind dissipation is defined by
\begin{align}\label{lem53:eq:Dup-definition}
\mathcal D_{\rm up}(e;t,T)
:=\frac12\int_t^T h^3
\sum_{i\in\Lambda_x}\sum_{j\in\Lambda_\theta}
\bigg[&\frac{|\cos\theta_j|}{h}
\big(e_{i,j}(s)-e_{i-e_1,j}(s)\big)^2\notag\\
&+\frac{|\sin\theta_j|}{h}
\big(e_{i,j}(s)-e_{i-e_2,j}(s)\big)^2
\bigg]\,ds.
\end{align}
To justify this identity, fix $s$ and $j$, and set $a_j=\cos\theta_j$.
The $x_1$-part of the upwind operator is defined by 
\begin{align*}
Trans^-_1(e)_{i,j}
=I_{\{a_j>0\}}a_j\frac{e_{i+e_1,j}-e_{i,j}}{h}
+I_{\{a_j<0\}}a_j\frac{e_{i,j}-e_{i-e_1,j}}{h}.
\end{align*}
If $a_j>0$, periodicity of the grid gives
\begin{align*}
h^3\sum_{i\in\Lambda_x}e_{i,j}\,a_j\frac{e_{i+e_1,j}-e_{i,j}}{h}
&=\frac{h^3a_j}{h}\sum_{i\in\Lambda_x}
\big(e_{i,j}e_{i+e_1,j}-e_{i,j}^2\big)\\
&=-\frac{h^3a_j}{2h}\sum_{i\in\Lambda_x}
\big(e_{i+e_1,j}-e_{i,j}\big)^2.
\end{align*}
If $a_j<0$, then similarly
\begin{align*}
h^3\sum_{i\in\Lambda_x}e_{i,j}\,a_j\frac{e_{i,j}-e_{i-e_1,j}}{h}
&=\frac{h^3a_j}{h}\sum_{i\in\Lambda_x}
\big(e_{i,j}^2-e_{i,j}e_{i-e_1,j}\big)\\
&=\frac{h^3a_j}{2h}\sum_{i\in\Lambda_x}
\big(e_{i,j}-e_{i-e_1,j}\big)^2\\
&=-\frac{h^3|a_j|}{2h}\sum_{i\in\Lambda_x}
\big(e_{i,j}-e_{i-e_1,j}\big)^2.
\end{align*}
In the case $a_j>0$, the square with $e_{i+e_1,j}-e_{i,j}$ is equal,
after shifting the index $i$, to the square with $e_{i,j}-e_{i-e_1,j}$.
Thus, for every $j$,
\begin{align*}
h^3\sum_{i\in\Lambda_x} e_{i,j}\,Trans^-_1(e)_{i,j}
=-\frac12 h^3\sum_{i\in\Lambda_x}\frac{|a_j|}{h}
\big(e_{i,j}-e_{i-e_1,j}\big)^2.
\end{align*}
Summing over $j$ and integrating in time gives precisely the positive
contribution \eqref{lem53:eq:Dup-definition} in the energy identity, because the equation
contains the term $-Trans^-(e)$.  The $x_2$-part can be estimated by the same way.  Applying Young's inequality and the backward Gronwall
inequality to \eqref{lem53:eq:energy}, and using \eqref{lem53:eq:R}, gives
\begin{align*}
\sup_{t\in[0,T]}\|e(t)\|_{L_h^2(\mathcal G_h)}^2
+\int_0^T\|\partial_\theta^h e(s)\|_{L_h^2(\mathcal G_h)}^2\,ds
\le C_T\|\phi_1\|_{C^4(\mathcal X)}^2h^2.
\end{align*}
We have proved \eqref{lem53:eq:L2} and also obtained
\begin{align}\label{lem53:eq:discrete-grad-error}
\left(\int_0^T\|\partial_\theta^h(\mathcal I_h\phi(s)-\phi^h(s))\|_{L_h^2(\mathcal G_h)}^2\,ds\right)^{1/2}
\le C_T\|\phi_1\|_{C^4(\mathcal X)}h.
\end{align}
To prove \eqref{lem53:eq:grad}, we pass from the discrete derivative of the interpolation error to the difference
between the continuous and discrete derivatives.  Taylor's formula gives, for every
grid point $(i,j)$,
\begin{align}\label{taylor-expansion-2}
\left|
(\partial_\theta^h\mathcal I_h\phi)_{i,j}
-(\mathcal I_h\partial_\theta\phi)_{i,j}
\right|
\le C h\,\|\partial_{\theta\theta}\phi\|_{L^\infty(\mathcal X)}.
\end{align}
For the forward difference $\partial_\theta^h$ in the $\theta$ variable,
\begin{align*}
(\partial_\theta^h\mathcal I_h\phi)_{i,j}
=\frac{\phi(x_i,\theta_j+h)-\phi(x_i,\theta_j)}{h}.
\end{align*}
By Taylor's formula, for some $\eta\in(0,1)$,
\begin{align*}
\phi(x_i,\theta_j+h)
=\phi(x_i,\theta_j)
+h\partial_\theta\phi(x_i,\theta_j)
+\frac{h^2}{2}\partial_{\theta\theta}\phi(x_i,\theta_j+\eta h).
\end{align*}
It follows that
\begin{align*}
(\partial_\theta^h\mathcal I_h\phi)_{i,j}
-(\mathcal I_h\partial_\theta\phi)_{i,j}
=\frac{h}{2}\partial_{\theta\theta}\phi(x_i,\theta_j+\eta h),
\end{align*}
and \eqref{taylor-expansion-2} follows.  If the backward difference is used instead,
one expands $\phi(x_i,\theta_j-h)$ around $(x_i,\theta_j)$, and obtains the
same estimate.
Using \eqref{eq:continuous-backward-regularity}, we obtain
\begin{align*}
\left(\int_t^T
\|\partial_\theta^h\mathcal I_h\phi(s)-\mathcal I_h\partial_\theta\phi(s)\|_{L_h^2(\mathcal G_h)}^2\,ds\right)^{1/2}
\le C_T\|\phi_1\|_{C^2(\mathcal X)}h .
\end{align*}
Combining this bound with \eqref{lem53:eq:discrete-grad-error} gives
\begin{align*}
\left(\int_t^T
\|\mathcal I_h\partial_\theta\phi(s)-\partial_\theta^h\phi^h(s)\|_{L_h^2(\mathcal G_h)}^2\,ds\right)^{1/2}
\le C_T\|\phi_1\|_{C^4(\mathcal X)}h,
\end{align*}
which proves \eqref{lem53:eq:grad}.

We turn to the product estimate \eqref{lem53:eq:product}, for which we need to show that
\begin{align*}
\int_0^T
\left\|
\partial_\theta^h\phi^{1,h}\,\partial_\theta^h\phi^{2,h}
-\mathcal I_h\big(\partial_\theta\phi^1\,\partial_\theta\phi^2\big)
\right\|_{L_h^2(\mathcal G_h)}\,ds
\le C_T\|\phi_1\|_{C^4(\mathcal X)}\|\phi_2\|_{C^4(\mathcal X)}\,h. 
\end{align*}
Applying Lemma~\ref{lem:discrete-backward-stability} with terminal datum
$\phi^{\ell,h}(T)=\mathcal I_h\phi_\ell$, and bounding the terminal difference
quotients by the corresponding derivatives, gives
\begin{align}
\sup_{s\in[0,T]}\|\partial_\theta^h\phi^{\ell,h}(s)\|_{L_h^\infty(\mathcal G_h)}
\le C_T\|\phi_\ell\|_{C^2(\mathcal X)},\qquad \ell=1,2. \label{lem53:eq:Linfty}
\end{align}

We decompose the expression inside the norm in \eqref{lem53:eq:product}:
\begin{align}\label{lem53:eq:product-decomposition}
\partial_\theta^h\phi^{1,h}\,\partial_\theta^h\phi^{2,h}
-\mathcal I_h(\partial_\theta\phi^1\,\partial_\theta\phi^2)&=
\big(\partial_\theta^h\phi^{1,h}-\partial_\theta^h\mathcal I_h\phi^1\big)
\partial_\theta^h\phi^{2,h}
+\partial_\theta^h\mathcal I_h\phi^1
\big(\partial_\theta^h\phi^{2,h}-\partial_\theta^h\mathcal I_h\phi^2\big)\nonumber\\
&\quad+
\big(\partial_\theta^h\mathcal I_h\phi^1\,\partial_\theta^h\mathcal I_h\phi^2
-\mathcal I_h(\partial_\theta\phi^1\,\partial_\theta\phi^2)\big).
\end{align}
We estimate the three terms separately.  For the first term, by the discrete
$L_h^2(\mathcal G_h)$--$L_h^\infty(\mathcal G_h)$ inequality and \eqref{lem53:eq:Linfty},
\begin{align*}
&\int_0^T
\left\|
\big(\partial_\theta^h\phi^{1,h}
-\partial_\theta^h\mathcal I_h\phi^1\big)
\partial_\theta^h\phi^{2,h}
\right\|_{L_h^2(\mathcal G_h)}\,ds\\
&\le
\sup_{s\in[0,T]}\|\partial_\theta^h\phi^{2,h}(s)\|_{L_h^\infty(\mathcal G_h)}
\int_0^T
\|\partial_\theta^h(\phi^{1,h}(s)-\mathcal I_h\phi^1(s))\|_{L_h^2(\mathcal G_h)}\,ds\\
&\le
C_T\|\phi_2\|_{C^2(\mathcal X)}
T^{1/2}
\left(\int_0^T
\|\partial_\theta^h(\phi^{1,h}(s)-\mathcal I_h\phi^1(s))\|_{L_h^2(\mathcal G_h)}^2\,ds
\right)^{1/2}\\
&\le
C_T\|\phi_1\|_{C^4(\mathcal X)}\|\phi_2\|_{C^2(\mathcal X)}\,h,
\end{align*}
where in the last line we used \eqref{lem53:eq:discrete-grad-error} applied to
$\phi^1$.  For the second term we first note that Taylor's formula gives
\begin{align*}
\|\partial_\theta^h\mathcal I_h\phi^1(s)\|_{L_h^\infty(\mathcal G_h)}
\le
\|\mathcal I_h\partial_\theta\phi^1(s)\|_{L_h^\infty(\mathcal G_h)}
+Ch\|\partial_{\theta\theta}\phi^1(s)\|_{L^\infty(\mathcal X)}
\le C_T\|\phi_1\|_{C^2(\mathcal X)}.
\end{align*}
Another application of \eqref{lem53:eq:discrete-grad-error} gives
\begin{align*}
&\int_0^T
\left\|
\partial_\theta^h\mathcal I_h\phi^1
\big(\partial_\theta^h\phi^{2,h}
-\partial_\theta^h\mathcal I_h\phi^2\big)
\right\|_{L_h^2(\mathcal G_h)}\,ds\\
&\le
C_T\|\phi_1\|_{C^2(\mathcal X)}
T^{1/2}
\left(\int_0^T
\|\partial_\theta^h(\phi^{2,h}(s)-\mathcal I_h\phi^2(s))\|_{L_h^2(\mathcal G_h)}^2\,ds
\right)^{1/2}\\
&\le
C_T\|\phi_1\|_{C^2(\mathcal X)}\|\phi_2\|_{C^4(\mathcal X)}\,h.
\end{align*}

For the third term in \eqref{lem53:eq:product-decomposition}, a purely deterministic consistency error, at each grid point write
\begin{align*}
\rho_h^\ell
:=\partial_\theta^h\mathcal I_h\phi^\ell-\mathcal I_h\partial_\theta\phi^\ell,
\qquad \ell=1,2.
\end{align*}
Taylor's formula yields
\begin{align*}
\|\rho_h^\ell(s)\|_{L_h^\infty(\mathcal G_h)}
\le Ch\|\partial_{\theta\theta}\phi^\ell(s)\|_{L^\infty(\mathcal X)}
\le C_T h\|\phi_\ell\|_{C^2(\mathcal X)}.
\end{align*}
Using
\begin{equation*}
\partial_\theta^h\mathcal I_h\phi^\ell
=\mathcal I_h\partial_\theta\phi^\ell+\rho_h^\ell,
\end{equation*}
we obtain
\begin{align*}
\partial_\theta^h\mathcal I_h\phi^1\,
\partial_\theta^h\mathcal I_h\phi^2
-\mathcal I_h(\partial_\theta\phi^1\,\partial_\theta\phi^2)=
\rho_h^1\,\mathcal I_h\partial_\theta\phi^2
+\rho_h^2\,\mathcal I_h\partial_\theta\phi^1
+\rho_h^1\rho_h^2.
\end{align*}
It follows that
\begin{align*}
\int_0^T
\left\|
\partial_\theta^h\mathcal I_h\phi^1\,
\partial_\theta^h\mathcal I_h\phi^2
-\mathcal I_h(\partial_\theta\phi^1\,\partial_\theta\phi^2)
\right\|_{L_h^2(\mathcal G_h)}\,ds
\le C_T\|\phi_1\|_{C^2(\mathcal X)}\|\phi_2\|_{C^2(\mathcal X)}\,h.
\end{align*}
Combining the three bounds and increasing the constant if necessary proves
\eqref{lem53:eq:product}.
\end{proof}

\begin{lemma}\label{lem:mean-consistency}
Let $\bar F=\mathbb EF$ and $\mu^N$ be as in \eqref{emipirical_density}, so that
$\bar F$ solves
\eqref{eq:discrete-meanfield}.
For every $t\in[0,T]$ and every $\eta\in C^4(\mathcal X)$,
\begin{equation}\label{eq:mean-consistency}
 \left|\langle\bar F(t),\mathcal I_h\eta\rangle_h
 -\langle\mathbb E\mu_t^N,\eta\rangle\right|
 \leq C_T\big(h+\mathcal E_{\rm init}(N,h;4)\big)\|\eta\|_{C^4(\mathcal X)}.
\end{equation}
Here $C_T$ may also depend on $f_{0,\max}$, but is independent of $N$ and $h$.
If \eqref{eq:initial-consistency-assumption} holds, the right-hand side is bounded by
$C_Th\|\eta\|_{C^4(\mathcal X)}$, where the constant also depends on $C_{\rm init}$.
\end{lemma}

\begin{proof}
Fix $t\in[0,T]$ and $\eta\in C^4(\mathcal X)$.  Let $\phi$ be the solution on
$[0,t]\times\mathcal X$ of the terminal-value problem
\begin{align}\label{eq:mean-consistency-continuous-backward-flow}
 \partial_s\phi(s,x,\theta)
 &=-\partial_{\theta\theta}\phi(s,x,\theta)
   -\cos\theta\,\partial_{x_1}\phi(s,x,\theta)
   -\sin\theta\,\partial_{x_2}\phi(s,x,\theta),\notag\\
 \phi(t,x,\theta)&=\eta(x,\theta).
\end{align}
Let $\phi^h$ be the solution on $[0,t]$ of the corresponding discrete
terminal-value problem
\begin{align}\label{eq:mean-consistency-discrete-backward-flow}
 \partial_s\phi^h(s)&=-L_h\phi^h(s),
 \qquad \phi^h(t)=\mathcal I_h\eta,
\end{align}
where $L_h$ is the discrete backward generator defined in
\eqref{eq:backward-discrete-generator}.
This finite-dimensional linear system of ordinary differential equations
has a unique solution for every terminal datum. 
We first verify the discrete
forward--backward duality.  Since $\partial_s\bar F=L_h^*\bar F$ by
\eqref{eq:discrete-meanfield}, while
$\partial_s\phi^h=-L_h\phi^h$, the adjointness identity
\eqref{eq:discrete-adjointness} gives
\begin{align*}
\frac d{ds}\langle\bar F(s),\phi^h(s)\rangle_h
&=\langle L_h^*\bar F(s),\phi^h(s)\rangle_h
  +\langle\bar F(s),-L_h\phi^h(s)\rangle_h\\
&=\langle\bar F(s),L_h\phi^h(s)\rangle_h
  -\langle\bar F(s),L_h\phi^h(s)\rangle_h=0.
\end{align*}
This pairing is independent of $s$.  Evaluating it at $s=t$ and
$s=0$, and using $\phi^h(t)=\mathcal I_h\eta$, yields
\begin{equation}\label{eq:mean-consistency-discrete-duality}
 \langle\bar F(t),\mathcal I_h\eta\rangle_h
 =\langle F_{0,h},\phi^h(0)\rangle_h.
\end{equation}

For the continuous equation, write
$\bar\mu_s^N:=\mathbb E\mu_s^N$.  Its weak forward equation \eqref{eq:particle-mean-equation} and
periodic integration by parts imply
\begin{align*}
\frac d{ds}\langle\bar\mu_s^N,\phi(s)\rangle
&=\left\langle
 \partial_{\theta\theta}\bar\mu_s^N
 -\cos\theta\,\partial_{x_1}\bar\mu_s^N
 -\sin\theta\,\partial_{x_2}\bar\mu_s^N,
 \phi(s)\right\rangle
 +\langle\bar\mu_s^N,\partial_s\phi(s)\rangle\\
&=\left\langle\bar\mu_s^N,
 \partial_{\theta\theta}\phi(s)
 +\cos\theta\,\partial_{x_1}\phi(s)
 +\sin\theta\,\partial_{x_2}\phi(s)
 +\partial_s\phi(s)\right\rangle=0,
\end{align*}
where the last equality follows from
\eqref{eq:mean-consistency-continuous-backward-flow}. Since the initial empirical measure
is deterministic, $\bar\mu_0^N=\mu_0^N$, and
\begin{equation*}
 \langle\mathbb E\mu_t^N,\eta\rangle
 =\langle\mu_0^N,\phi(0)\rangle.
\end{equation*}
This forward--backward duality is the key mechanism that reduces the
comparison at positive times to initial-data and backward-flow consistency errors.
Using the two duality identities and inserting
$\langle F_{0,h},\mathcal I_h\phi(0)\rangle_h$, we obtain
\begin{align*}
\left|\langle\bar F(t),\mathcal I_h\eta\rangle_h
 -\langle\mathbb E\mu_t^N,\eta\rangle\right|\leq
 \left|\langle F_{0,h},\mathcal I_h\phi(0)\rangle_h
 -\langle\mu_0^N,\phi(0)\rangle\right|
 +\left|\langle F_{0,h},
 \phi^h(0)-\mathcal I_h\phi(0)\rangle_h\right|.
\end{align*}
The first term is estimated directly from the definition
\eqref{eq:initial-error}.  If $\|\phi(0)\|_{C^4(\mathcal X)}=0$, this term vanishes.
Otherwise,
$\phi(0)/\|\phi(0)\|_{C^4(\mathcal X)}$ has $C^4$-norm one and is
admissible in the supremum in \eqref{eq:initial-error}.  By linearity,
\begin{align*}
\left|\langle F_{0,h},\mathcal I_h\phi(0)\rangle_h
 -\langle\mu_0^N,\phi(0)\rangle\right|&=\|\phi(0)\|_{C^4(\mathcal X)}
 \left|
 \left\langle F_{0,h},
 \mathcal I_h\frac{\phi(0)}{\|\phi(0)\|_{C^4(\mathcal X)}}\right\rangle_h
 -\left\langle\mu_0^N,
 \frac{\phi(0)}{\|\phi(0)\|_{C^4(\mathcal X)}}\right\rangle
 \right|\\
&\leq
 \mathcal E_{\rm init}(N,h;4)\|\phi(0)\|_{C^4(\mathcal X)}.
\end{align*}
Since the terminal value of the backward equation is $\phi(t)=\eta$,
the regularity estimate \eqref{eq:continuous-backward-regularity}, applied
on the interval $[0,t]$, yields
\begin{equation*}
 \|\phi(0)\|_{C^4(\mathcal X)}\leq C_t\|\eta\|_{C^4(\mathcal X)}
 \leq C_T\|\eta\|_{C^4(\mathcal X)}.
\end{equation*}
The first term is therefore bounded by
$C_T\mathcal E_{\rm init}(N,h;4)\|\eta\|_{C^4(\mathcal X)}$.
For the second term, the discrete Cauchy--Schwarz inequality and
\eqref{lem53:eq:L2} give
\begin{align*}
 \left|\langle F_{0,h},
 \phi^h(0)-\mathcal I_h\phi(0)\rangle_h\right|
 &\leq \|F_{0,h}\|_{L_h^2(\mathcal G_h)}
 \|\phi^h(0)-\mathcal I_h\phi(0)\|_{L_h^2(\mathcal G_h)}\\
 &\leq C_T h\|F_{0,h}\|_{L_h^2(\mathcal G_h)}\|\eta\|_{C^4(\mathcal X)}.
\end{align*}
The cell-average definition
\eqref{eq:cell-average-initial-data} and \eqref{eq:intro-initial-bounds} imply
\begin{equation*}
 \|F_{0,h}\|_{L_h^2(\mathcal G_h)}^2
 =h^3\sum_{z\in\mathcal G_h}|F_{0,h}(z)|^2
 \leq Cf_{0,\max}^2,
\end{equation*}
so this bound is uniform in $h$.  Combining the preceding estimates proves
\eqref{eq:mean-consistency}.  Moreover,
Condition~\eqref{eq:initial-consistency-assumption} gives
$h+\mathcal E_{\rm init}(N,h;4)\leq(1+C_{\rm init})h$, proving the last assertion.
\end{proof}

For the finite-dimensional fluctuation vectors, fix
$M\in\mathbb N$ and let
\begin{align*}
 0<T_1\leq\cdots\leq T_M\leq T
\end{align*}
be the observation times, and let
$\varphi_1,\ldots,\varphi_M\in C^5(\mathcal X)$ be the corresponding terminal
test functions.  For each $m\in\{1,\ldots,M\}$, let $\phi_m$ solve
the backward equation on $[0,T_m]\times\mathcal X$,
\begin{align}\label{eq:multitime-continuous-backward-flow}
 \partial_s\phi_m(s,x,\theta)
 &=-\partial_{\theta\theta}\phi_m(s,x,\theta)
   -\cos\theta\,\partial_{x_1}\phi_m(s,x,\theta)
   -\sin\theta\,\partial_{x_2}\phi_m(s,x,\theta),\notag\\
 \phi_m(T_m,x,\theta)&=\varphi_m(x,\theta),
\end{align}
and let the grid function $\phi_m^h$ solve the backward equation on $[0,T_m]$,
\begin{align}\label{eq:multitime-discrete-backward-flow}
 \partial_s\phi_m^h(s)&=-L_h\phi_m^h(s),
 \qquad \phi_m^h(T_m)=\mathcal I_h\varphi_m.
\end{align}
Equation \eqref{eq:multitime-discrete-backward-flow} is
\eqref{eq:discrete-backward-test-flow} with terminal time $T_m$ and terminal
datum $\mathcal I_h\varphi_m$.  To use these fields on the whole interval $[0,T]$,
we extend them constantly after their terminal times:
\begin{align*}
 \phi_m(s)=\varphi_m,\qquad
 \phi_m^h(s)=\mathcal I_h\varphi_m,\qquad T_m\leq s\leq T.
\end{align*}
The particle and discrete fields have the following martingale representations.

\begin{proposition}
\label{prop:martingale-representations}
Let the observation times $T_1,\ldots,T_M$, terminal functions
$\varphi_1,\ldots,\varphi_M\in C^5(\mathcal X)$, and the associated backward
solutions $\phi_m,\phi_m^h$ be as above.  For every
$m\in\{1,\ldots,M\}$, define
the centered processes
\begin{align*}
 M_s^{N,m}&:=\sqrt N\left(
 \langle\mu_{s\wedge T_m}^N,\phi_m(s\wedge T_m)\rangle
 -\mathbb E\langle\mu_{s\wedge T_m}^N,
 \phi_m(s\wedge T_m)\rangle\right),\\
 M_s^{h,N,m}&:=\sqrt N\left(
 \langle F(s\wedge T_m),\phi_m^h(s\wedge T_m)\rangle_h
 -\mathbb E\langle F(s\wedge T_m),
 \phi_m^h(s\wedge T_m)\rangle_h\right).
\end{align*}
These processes are continuous martingales.  For every
$k,\ell\in\{1,\ldots,M\}$, their cross-variations are given, for
$0\leq t<T_k\wedge T_\ell$,
\begin{align}
 [M^{N,k},M^{N,\ell}]_t
 &=2\int^t_0\left\langle\mu_s^N,
 \partial_\theta\phi_k(s)\partial_\theta\phi_\ell(s)
 \right\rangle ds,
 \label{eq:particle-bracket}\\
 [M^{h,N,k},M^{h,N,\ell}]_t
 &=2\int^t_0\left\langle F^+(s),
 \partial_\theta^h\phi_k^h(s)\partial_\theta^h\phi_\ell^h(s)
 \right\rangle_h ds.
 \label{eq:discrete-bracket}
\end{align}
\end{proposition}

\begin{proof}
For the particle system, It\^o's formula gives, for $s<T_m$,
\begin{align*}
 d\phi_m(s,X_s^r,\theta_s^r)
 &=\left(\partial_s\phi_m+L\phi_m\right)
 (s,X_s^r,\theta_s^r)ds
 +\sqrt2\,\partial_\theta\phi_m
 (s,X_s^r,\theta_s^r)dB_s^r\\
 &=\sqrt2\,\partial_\theta\phi_m
 (s,X_s^r,\theta_s^r)dB_s^r.
\end{align*}
After summing over the particles and centering, this proves that $M^{N,m}$ is a
martingale and gives
\begin{equation*}
 dM_s^{N,m}=\sqrt{\frac2N}\sum_{r=1}^N
 \partial_\theta\phi_m(s,X_s^r,\theta_s^r)dB_s^r.
\end{equation*}
Independence of the Brownian motions immediately yields
\eqref{eq:particle-bracket}.

For the discrete system, adjointness in
Lemma~\ref{lem:structural-identities} and the backward equation give
\begin{align*}
 d\langle F(s),\phi_m^h(s)\rangle_h
 &=\langle L_h^*F(s),\phi_m^h(s)\rangle_hds
 +\langle F(s),-L_h\phi_m^h(s)\rangle_hds\\
 &\quad+\sqrt{\frac2N}\sum_{z\in\mathcal G_h}
 \langle\mathcal B_{h,z}(F(s)),\phi_m^h(s)\rangle_hd\beta_z(s)\\
 &=\sqrt{\frac2N}\sum_{z\in\mathcal G_h}
 \langle\mathcal B_{h,z}(F(s)),\phi_m^h(s)\rangle_hd\beta_z(s).
\end{align*}
Centering and multiplying by $\sqrt N$ proves the martingale assertion.  The
quadratic-variation identity \eqref{eq:discrete-carre-du-champ} then gives
\eqref{eq:discrete-bracket}.  This completes the proof. 
\end{proof}

\begin{lemma}\label{lem:centered-observable-moments}
Assume the hypotheses of Lemma~\ref{lem:negative-part-estimate}.  For every
$p\geq2$, $s\in[0,T]$, continuous test function $\eta\in C(\mathcal X)$,
and deterministic grid function $\eta^h:\mathcal G_h\to\mathbb R$, one has
\begin{align}
 \left\|\sqrt N\langle\mu_s^N-\mathbb E\mu_s^N,\eta\rangle\right\|_{L^p(\Omega)}
 &\leq C_p\|\eta\|_{L^\infty(\mathcal X)},\label{eq:particle-centered-observable-moment}\\
 \left\|\sqrt N\langle F(s)-\bar F(s),\eta^h\rangle_h\right\|_{L^p(\Omega)}
 &\leq C_p\|\eta^h\|_{L_h^2(\mathcal G_h)}.\label{eq:discrete-centered-observable-moment}
\end{align}
Here the constants may depend on $p,T,f_{0,\min},f_{0,\max}$, but
are independent of $N$, $h$, and $s$.  Moreover, for the martingales introduced in
Proposition~\ref{prop:martingale-representations},
\begin{equation}\label{eq:martingale-vector-maximal-moments}
 \mathbb E\sup_{0\leq s\leq T}
 \left(\left|(M_s^{N,m})_{m=1}^M\right|^p
 +\left|(M_s^{h,N,m})_{m=1}^M\right|^p\right)\leq C_p.
\end{equation}
In this last estimate, $C_p$ may also depend on $M$ and the terminal test functions.
\end{lemma}

\begin{proof}
We have
\begin{align*}
 \sqrt N\langle\mu_s^N-\mathbb E\mu_s^N,\eta\rangle
 &=\frac1{\sqrt N}\sum_{r=1}^N
 \left[\eta(X_{1,s}^r,X_{2,s}^r,\theta_s^r)
 -\mathbb E\eta(X_{1,s}^r,X_{2,s}^r,\theta_s^r)\right].
\end{align*}
For fixed $s$, the random variables
\begin{equation*}
 \eta(X_{1,s}^r,X_{2,s}^r,\theta_s^r)
 -\mathbb E\eta(X_{1,s}^r,X_{2,s}^r,\theta_s^r),
 \qquad r=1,\ldots,N,
\end{equation*}
are independent and centered, since the particle trajectories are driven by
independent Brownian motions and start from deterministic points.  Their
absolute values are bounded by $2\|\eta\|_{L^\infty(\mathcal X)}$.  The
Marcinkiewicz--Zygmund inequality gives
\begin{align*}
 \mathbb E\left|
 \sqrt N\langle\mu_s^N-\mathbb E\mu_s^N,\eta\rangle
 \right|^p
 &\leq \frac{C_p}{N^{p/2}}
 \mathbb E\left(\sum_{r=1}^N
 \left|\eta(X_{1,s}^r,X_{2,s}^r,\theta_s^r)
 -\mathbb E\eta(X_{1,s}^r,X_{2,s}^r,\theta_s^r)\right|^2
 \right)^{p/2}\\
 &\leq \frac{C_p}{N^{p/2}}
 \left(4N\|\eta\|_{L^\infty(\mathcal X)}^2\right)^{p/2}
 \leq C_p\|\eta\|_{L^\infty(\mathcal X)}^p.
\end{align*}
Taking the $p$th root proves
\eqref{eq:particle-centered-observable-moment}.

For the discrete estimate \eqref{eq:discrete-centered-observable-moment}, let $\chi^h(r)$, $0\leq r\leq s$, solve the discrete
backward equation \eqref{eq:discrete-backward-test-flow} with terminal time
$s$ and terminal value $\chi^h(s)=\eta^h$, and set
\begin{equation*}
 \mathscr M_r:=\sqrt N\langle F(r)-\bar F(r),\chi^h(r)\rangle_h.
\end{equation*}
Forward--backward duality and the deterministic initial condition give, with
$\mathcal B_{h,z}$ defined in \eqref{eq:discrete-noise-coefficient},
\begin{equation*}
 \mathscr M_s
 =\sqrt2\sum_{z\in\mathcal G_h}\int_0^s
 \langle\mathcal B_{h,z}(F(r)),\chi^h(r)\rangle_h\,d\beta_z(r).
\end{equation*}
The quadratic-variation identity \eqref{eq:discrete-carre-du-champ} and the
backward energy estimate \eqref{eq:general-backward-energy} give
\begin{align*}
 [\mathscr M]_s
 &=2\int_0^s\sum_{z\in\mathcal G_h}
 \left|\langle\mathcal B_{h,z}(F(r)),\chi^h(r)\rangle_h\right|^2\,dr\\
 &=2\int_0^s\left\langle F^+(r),
 |\partial_\theta^h\chi^h(r)|^2\right\rangle_h\,dr\\
 &\leq2\sup_{\substack{z\in\mathcal G_h\\0\leq r\leq T}}F_z^+(r)
 \int_0^s\|\partial_\theta^h\chi^h(r)\|_{L_h^2(\mathcal G_h)}^2\,dr\\
 &\leq\sup_{\substack{z\in\mathcal G_h\\0\leq r\leq T}}F_z^+(r)
 \|\eta^h\|_{L_h^2(\mathcal G_h)}^2.
\end{align*}
Since $\chi^h(s)=\eta^h$, the definition of $\mathscr M$ and the Burkholder--Davis--Gundy
inequality yield
\begin{align*}
 \left\|\sqrt N\langle F(s)-\bar F(s),\eta^h\rangle_h
 \right\|_{L^p(\Omega)}
 =&\|\mathscr M_s\|_{L^p(\Omega)}\leq C_p\|[\mathscr M]_s^{1/2}\|_{L^p(\Omega)}\\
 \leq& C_p
 \left\|\sup_{\substack{z\in\mathcal G_h\\0\leq r\leq T}}
 F_z^+(r)\right\|_{L^{p/2}(\Omega)}^{1/2}
 \|\eta^h\|_{L_h^2(\mathcal G_h)}
 \leq C_p\|\eta^h\|_{L_h^2(\mathcal G_h)}.
\end{align*}
The last inequality follows from \eqref{es-3}, applied with exponent $p/2$,
and proves \eqref{eq:discrete-centered-observable-moment}.

To prove \eqref{eq:martingale-vector-maximal-moments}, recall that the
martingales in Proposition~\ref{prop:martingale-representations} are stopped
at $T_m$.  Since the backward solutions attain their terminal data there,
\begin{align*}
 M_T^{N,m}
 &=\sqrt N\langle\mu_{T_m}^N-\mathbb E\mu_{T_m}^N,\varphi_m\rangle,\\
 M_T^{h,N,m}
 &=\sqrt N\langle F(T_m)-\bar F(T_m),\mathcal I_h\varphi_m\rangle_h.
\end{align*}
The estimates \eqref{eq:particle-centered-observable-moment} and
\eqref{eq:discrete-centered-observable-moment} imply
\begin{align*}
 \mathbb E|M_T^{N,m}|^p
 &\leq C_p\|\varphi_m\|_{L^\infty(\mathcal X)}^p,\\
 \mathbb E|M_T^{h,N,m}|^p
 &\leq C_p\|\mathcal I_h\varphi_m\|_{L_h^2(\mathcal G_h)}^p
 \leq C_p|\mathcal X|^{p/2}\|\varphi_m\|_{L^\infty(\mathcal X)}^p.
\end{align*}
Doob's $L^p$ inequality gives, for each
$m\in\{1,\ldots,M\}$,
\begin{align*}
 \mathbb E\sup_{0\leq s\leq T}|M_s^{N,m}|^p
 &\leq\left(\frac p{p-1}\right)^p\mathbb E|M_T^{N,m}|^p\leq C_p,\\
 \mathbb E\sup_{0\leq s\leq T}|M_s^{h,N,m}|^p
 &\leq\left(\frac p{p-1}\right)^p\mathbb E|M_T^{h,N,m}|^p\leq C_p.
\end{align*}
For every $(a_1,\ldots,a_M)\in\mathbb R^M$ and $p\geq2$,
\begin{equation*}
 |(a_m)_{m=1}^M|^p
 \leq M^{p/2-1}\sum_{m=1}^M|a_m|^p.
\end{equation*}
Applying this inequality to the two martingale vectors and summing the
preceding bounds over $m$ proves
\eqref{eq:martingale-vector-maximal-moments}.
\end{proof}

\begin{lemma}\label{lem:kolmogorov-regularity}
Fix the observation times $0<T_1\leq\cdots\leq T_M\leq T$ and
let $\phi_m$ be the corresponding continuous backward solutions of
\eqref{eq:multitime-continuous-backward-flow}.  For
$k,\ell\in\{1,\ldots,M\}$ and $s\in[0,T]$, set
\begin{equation}\label{eq:kolmogorov-derivative-bound}
 A_{k\ell}(s):=2I_{\{s<T_k\wedge T_\ell\}}
 \left\langle\mathbb E\mu_s^N,
 \partial_\theta\phi_k(s)\partial_\theta\phi_\ell(s)\right\rangle.
\end{equation}
The matrix $A(s)$ is bounded, piecewise continuous, and non-negative definite.  Let
$q\geq2$, and suppose that $\Psi\in C^q(\mathbb R^M)$ satisfies, for some
$\rho\geq0$,
\begin{equation}\label{eq:polynomial-derivative-norm}
 K_{q,\rho}(\Psi):=
 \max_{1\leq j\leq q}\sup_{y\in\mathbb R^M}
 (1+|y|)^{-\rho}|D^j\Psi(y)|<\infty.
\end{equation}
Then the terminal-value problem
\begin{equation}\label{eq:finite-dimensional-backward-equation}
 \partial_s\Psi_s+\frac12\sum_{k,\ell=1}^M
 A_{k\ell}(s)\partial_{k\ell}\Psi_s=0,
 \qquad \Psi_T=\Psi,
\end{equation}
admits a solution which is $C^q$ in the spatial variables and absolutely continuous
in time, and solves the equation for almost every $s$.  It satisfies
\begin{equation}\label{eq:kolmogorov-contraction}
 \sup_{0\leq s\leq T}\sup_{y\in\mathbb R^M}
 (1+|y|)^{-\rho}|D^j\Psi_s(y)|
 \leq C_{\rho,M,T,\boldsymbol\varphi}K_{q,\rho}(\Psi),
 \qquad 1\leq j\leq q.
\end{equation}
When $\rho=0$, the sharper contraction
$\|D^j\Psi_s\|_{L^\infty(\mathbb R^M)}\leq\|D^j\Psi\|_{L^\infty(\mathbb R^M)}$ holds for
$1\leq j\leq q$.
\end{lemma}

\begin{proof}
For $c\in\mathbb R^M$,
\begin{align*}
 c^TA(s)c
 &=\sum_{k,\ell=1}^M c_kA_{k\ell}(s)c_\ell\\
 &=2\sum_{k,\ell=1}^M c_kc_\ell
 I_{\{s<T_k\}}I_{\{s<T_\ell\}}
 \left\langle\mathbb E\mu_s^N,
 \partial_\theta\phi_k(s)\partial_\theta\phi_\ell(s)\right\rangle\\
 &=2\left\langle\mathbb E\mu_s^N,
 \left|\sum_{k=1}^Mc_kI_{\{s<T_k\}}
 \partial_\theta\phi_k(s)\right|^2\right\rangle\geq0.
\end{align*}
On an auxiliary probability space, let $B$ be a standard $M$-dimensional Brownian
motion, independent of all other random variables, and set
\begin{equation*}
 G_s:=\int_s^T A(r)^{1/2}\,dB_r.
\end{equation*}
Then $G_s$ is centered Gaussian with covariance $\int_s^TA(r)dr$.  The formula
\begin{equation}\label{eq:gaussian-backward-representation}
 \Psi_s(z)=\mathbb E\Psi(z+G_s)
\end{equation}
is well defined since the fundamental theorem of calculus and
\eqref{eq:polynomial-derivative-norm} give
\begin{equation*}
 |\Psi(y)|\leq|\Psi(0)|+C K_{q,\rho}(\Psi)(1+|y|)^{\rho+1}.
\end{equation*}
To identify this representation, for $0\leq s\leq r\leq T$ and
$z\in\mathbb R^M$, consider the time-inhomogeneous diffusion
\begin{equation*}
 X_r^{s,z}=z+\int_s^r A(u)^{1/2}\,dB_u.
\end{equation*}
Its generator at time $r$ is
$\frac12\sum_{k,\ell=1}^M A_{k\ell}(r)\partial_{k\ell}$, and
$X_T^{s,z}$ has the same law as $z+G_s$.  The standard backward
Kolmogorov formula shows that
$\Psi_s(z)=\mathbb E\Psi(X_T^{s,z})$ solves
\eqref{eq:finite-dimensional-backward-equation}.  This argument allows
$A(s)$ to be non-negative definite and, in particular, to vanish in some
directions or at some times.  Since $A$ is bounded and piecewise continuous,
$s\mapsto\Psi_s(z)$ is absolutely continuous, the equation holds for almost
every $s$, and $G_T=0$ gives the terminal condition $\Psi_T=\Psi$.

Differentiating \eqref{eq:gaussian-backward-representation} under the
expectation gives
\begin{equation*}
 D^j\Psi_s(z)=\mathbb E[D^j\Psi(z+G_s)].
\end{equation*}
The covariance matrices of $G_s$ are bounded uniformly in $s$, so
\begin{equation*}
 \mathbb E(1+|z+G_s|)^\rho
 \leq C_{\rho,M,T,\boldsymbol\varphi}(1+|z|)^\rho.
\end{equation*}
This proves \eqref{eq:kolmogorov-contraction}; when $\rho=0$, the representation gives
the stated contraction with constant one.  This completes the proof. 
\end{proof}

\begin{proposition}\label{prop:one-step-comparison}
Assume the hypotheses of Lemma~\ref{lem:negative-part-estimate},
$F(0)=F_{0,h}$, and deterministic particle initial positions.  Let
$0<T_1\leq\cdots\leq T_M\leq T$ and
$\varphi_m\in C^5(\mathcal X)$, $m=1,\ldots,M$.  Let $\phi_m$ and
$\phi_m^h$ be the continuous and discrete backward solutions
\eqref{eq:multitime-continuous-backward-flow}--\eqref{eq:multitime-discrete-backward-flow},
and let $M^{N,m}$ and $M^{h,N,m}$ be the martingales from
Proposition~\ref{prop:martingale-representations}.  We use
$\bar F$ from Section~\ref{sec-2} and the fluctuation vectors $Z_N$ and
$Z_{h,N}$ defined in \eqref{eq:intro-particle-vector}--\eqref{eq:intro-discrete-vector}.
For some $\rho\geq0$, let
$\Psi\in C^q(\mathbb R^M)$, $q\geq2$, satisfy
\eqref{eq:polynomial-derivative-norm}, and let $\Psi_s$ solve
\eqref{eq:finite-dimensional-backward-equation}.  For
$k,\ell\in\{1,\ldots,M\}$ and $0\leq s<T_k\wedge T_\ell$, set
\begin{equation*}
 g_{k\ell}(s)=\partial_\theta\phi_k(s)\partial_\theta\phi_\ell(s),
 \qquad
 g_{k\ell}^h(s)=\partial_\theta^h\phi_k^h(s)
 \partial_\theta^h\phi_\ell^h(s),
\end{equation*}
and define the augmented vectors
\begin{align}\label{eq:augmented-fluctuation-vectors}
 \widehat Z_N^{k\ell,s}
 &=\left((M_s^{N,m})_{m=1}^M,
 \sqrt N\langle\mu_s^N-\mathbb E\mu_s^N,g_{k\ell}(s)\rangle\right),\nonumber\\
 \widehat Z_{h,N}^{k\ell,s}
 &=\left((M_s^{h,N,m})_{m=1}^M,
 \sqrt N\langle F(s)-\bar F(s),g_{k\ell}^h(s)\rangle_h\right).
\end{align}
Then
\begin{align}
 \mathbb E\Psi(Z_{h,N})-\mathbb E\Psi(Z_N)
 ={}&\frac1{\sqrt N}\sum_{k,\ell=1}^M
 \int_0^{T_k\wedge T_\ell}
 \left\{\mathbb E\widehat\Psi_{k\ell,s}
 (\widehat Z_{h,N}^{k\ell,s})
 -\mathbb E\widehat\Psi_{k\ell,s}
 (\widehat Z_N^{k\ell,s})\right\}ds+R_{N,h},
 \label{eq:one-step-comparison}\\
\intertext{where}
 \widehat\Psi_{k\ell,s}(y,r):={}&\partial_{k\ell}\Psi_s(y)r.\nonumber
\end{align}
Furthermore,
\begin{equation}\label{eq:one-step-remainder}
 |R_{N,h}|\leq C\left(h+\mathcal E_{\rm init}(N,h;4)
 +\mathcal E_{\rm neg}(N,h)\right)
 K_{q,\rho}(\Psi),
\end{equation}
where the constant may depend on $q,\rho,M,T,f_{0,\min},f_{0,\max}$ and the test functions,
but is independent of $N$ and $h$.  
\end{proposition}

\begin{proof}
Set
\begin{equation*}
 \boldsymbol M_s^N:=(M_s^{N,1},\ldots,M_s^{N,M})
 \quad\text{and}\quad
 \tau_R^N:=\inf\{s\in[0,T]:|\boldsymbol M_s^N|\geq R\}\wedge T.
\end{equation*}
For $t\in[0,T]$, the multidimensional It\^o formula, applied up to
$t\wedge\tau_R^N$, gives
\begin{align}
 \Psi_{t\wedge\tau_R^N}(\boldsymbol M_{t\wedge\tau_R^N}^N)
 ={}&\Psi_0(0)
 +\int_0^{t\wedge\tau_R^N}
 \partial_s\Psi_s(\boldsymbol M_s^N)\,ds\notag\\
 &+\sum_{k=1}^M\int_0^{t\wedge\tau_R^N}
 \partial_k\Psi_s(\boldsymbol M_s^N)\,dM_s^{N,k}\notag\\
 &+\frac12\sum_{k,\ell=1}^M
 \int_0^{t\wedge\tau_R^N}
 \partial_{k\ell}\Psi_s(\boldsymbol M_s^N)
 \,d[M^{N,k},M^{N,\ell}]_s.
 \label{eq:stopped-particle-ito}
\end{align}
Here $\boldsymbol M_0^N=0$ because the initial particle configuration is
deterministic.  The cross-variation in the last term of
\eqref{eq:stopped-particle-ito} follows from the martingale representation
in the proof of Proposition~\ref{prop:martingale-representations}, for
$s<T_k\wedge T_\ell$,
\begin{align*}
 d[M^{N,k},M^{N,\ell}]_s
 &=\frac2N\sum_{r,r'=1}^N
 \partial_\theta\phi_k(s,X_s^r,\theta_s^r)
 \partial_\theta\phi_\ell(s,X_s^{r'},\theta_s^{r'})
 \,d[B^r,B^{r'}]_s\\
 &=\frac2N\sum_{r=1}^N
 \partial_\theta\phi_k(s,X_s^r,\theta_s^r)
 \partial_\theta\phi_\ell(s,X_s^r,\theta_s^r)\,ds\\
 &=2\langle\mu_s^N,g_{k\ell}(s)\rangle\,ds,
\end{align*}
where the second equality uses
$d[B^r,B^{r'}]_s=I_{\{r=r'\}}\,ds$.  The quadratic covariation
term in \eqref{eq:stopped-particle-ito} is therefore
\begin{align*}
 &\frac12\sum_{k,\ell=1}^M
 \int_0^{t\wedge\tau_R^N}
 \partial_{k\ell}\Psi_s(\boldsymbol M_s^N)
 \,d[M^{N,k},M^{N,\ell}]_s\\
 &\quad=\sum_{k,\ell=1}^M
 \int_0^{(t\wedge\tau_R^N)\wedge T_k\wedge T_\ell}
 \partial_{k\ell}\Psi_s(\boldsymbol M_s^N)
 \langle\mu_s^N,g_{k\ell}(s)\rangle\,ds.
\end{align*}
By the definition \eqref{eq:kolmogorov-derivative-bound} of
$A_{k\ell}$, the integrand satisfies
\begin{align*}
 2\langle\mu_s^N,g_{k\ell}(s)\rangle
 &=2\langle\mathbb E\mu_s^N,g_{k\ell}(s)\rangle
 +2\langle\mu_s^N-\mathbb E\mu_s^N,g_{k\ell}(s)\rangle\\
 &=A_{k\ell}(s)+\frac2{\sqrt N}
 \sqrt N\langle\mu_s^N-\mathbb E\mu_s^N,g_{k\ell}(s)\rangle.
\end{align*}
Substituting this identity into \eqref{eq:stopped-particle-ito} and using
\eqref{eq:finite-dimensional-backward-equation}, we obtain
\begin{align*}
 \Psi_{t\wedge\tau_R^N}(\boldsymbol M_{t\wedge\tau_R^N}^N)
 ={}&\Psi_0(0)
 +\sum_{k=1}^M\int_0^{t\wedge\tau_R^N}
 \partial_k\Psi_s(\boldsymbol M_s^N)\,dM_s^{N,k}\\
 &+\frac1{\sqrt N}\sum_{k,\ell=1}^M
 \int_0^{(t\wedge\tau_R^N)\wedge T_k\wedge T_\ell}
 \partial_{k\ell}\Psi_s(\boldsymbol M_s^N)
 \sqrt N\langle\mu_s^N-\mathbb E\mu_s^N,
 g_{k\ell}(s)\rangle\,ds.
\end{align*}
The stopped stochastic integral has expectation zero.  Taking $t=T$ gives
\begin{align*}
 \mathbb E\Psi_{\tau_R^N}(\boldsymbol M_{\tau_R^N}^N)=\Psi_0(0)
 +\frac1{\sqrt N}\sum_{k,\ell=1}^M
 \mathbb E\int_0^{\tau_R^N\wedge T_k\wedge T_\ell}
 \partial_{k\ell}\Psi_s(\boldsymbol M_s^N)
 \sqrt N\langle\mu_s^N-\mathbb E\mu_s^N,g_{k\ell}(s)\rangle\,ds.
\end{align*}
Since $\boldsymbol M^N$ has continuous paths on $[0,T]$,
$\tau_R^N\uparrow T$ almost surely. Moreover,
\eqref{eq:martingale-vector-maximal-moments},
\eqref{eq:kolmogorov-contraction}, and
\eqref{eq:particle-centered-observable-moment} imply
\begin{align*}
 &\mathbb E\left|
 \Psi_{\tau_R^N}(\boldsymbol M_{\tau_R^N}^N)
 -\Psi_T(\boldsymbol M_T^N)\right|\longrightarrow0,\\
 &\mathbb E\int_0^{T_k\wedge T_\ell}
 I_{\{s>\tau_R^N\}}
 \left|\partial_{k\ell}\Psi_s(\boldsymbol M_s^N)
 \right|
 \left|\sqrt N\langle\mu_s^N-\mathbb E\mu_s^N,
 g_{k\ell}(s)\rangle\right|\,ds
 \longrightarrow0.
\end{align*}
We may let $R\to\infty$ in the preceding identity.  Since
$\boldsymbol M_T^N=Z_N$, $\Psi_T=\Psi$, and
\begin{align*}
 \partial_{k\ell}\Psi_s(\boldsymbol M_s^N)
 \sqrt N\langle\mu_s^N-\mathbb E\mu_s^N,g_{k\ell}(s)\rangle=\widehat\Psi_{k\ell,s}
 (\widehat Z_N^{k\ell,s}),
\end{align*}
we obtain
\begin{align}
 \mathbb E\Psi(Z_N)=\Psi_0(0)
 +\frac1{\sqrt N}\sum_{k,\ell=1}^M
 \int_0^{T_k\wedge T_\ell}
 \mathbb E\widehat\Psi_{k\ell,s}
 (\widehat Z_N^{k\ell,s})\,ds.
 \label{eq:particle-recursive-identity}
\end{align}

For the discrete system, set
\begin{equation*}
 \boldsymbol M_s^{h,N}:=(M_s^{h,N,1},\ldots,M_s^{h,N,M}),
 \qquad
 \tau_R^{h,N}:=\inf\{s\in[0,T]:|\boldsymbol M_s^{h,N}|\geq R\}\wedge T.
\end{equation*}
Applying It\^o's formula up to $t\wedge\tau_R^{h,N}$ yields
\begin{align}
 \Psi_{t\wedge\tau_R^{h,N}}
 (\boldsymbol M_{t\wedge\tau_R^{h,N}}^{h,N})
 ={}&\Psi_0(0)
 +\int_0^{t\wedge\tau_R^{h,N}}
 \partial_s\Psi_s(\boldsymbol M_s^{h,N})\,ds\notag\\
 &+\sum_{k=1}^M\int_0^{t\wedge\tau_R^{h,N}}
 \partial_k\Psi_s(\boldsymbol M_s^{h,N})\,dM_s^{h,N,k}\notag\\
 &+\frac12\sum_{k,\ell=1}^M
 \int_0^{t\wedge\tau_R^{h,N}}
 \partial_{k\ell}\Psi_s(\boldsymbol M_s^{h,N})
 \,d[M^{h,N,k},M^{h,N,\ell}]_s.
 \label{eq:stopped-discrete-ito}
\end{align}
By \eqref{eq:discrete-bracket}, its second-order term contains
$\langle F^+,g_{k\ell}^h\rangle_h$. We decompose this quantity as
\begin{align*}
 \langle F^+,g_{k\ell}^h\rangle_h
 =\langle\bar F,g_{k\ell}^h\rangle_h
 +\frac1{\sqrt N}\sqrt N\langle F-\bar F,g_{k\ell}^h\rangle_h
 +\langle F^-,g_{k\ell}^h\rangle_h.
\end{align*}
After adding and subtracting
$\langle\mathbb E\mu_s^N,g_{k\ell}(s)\rangle$ and recalling the definition
of $A_{k\ell}$, the sum of the time derivative and the deterministic
second-order term in \eqref{eq:stopped-discrete-ito} becomes
\begin{align*}
 &\partial_s\Psi_s(\boldsymbol M_s^{h,N})
 +\sum_{k,\ell=1}^M I_{\{s<T_k\wedge T_\ell\}}
 \partial_{k\ell}\Psi_s(\boldsymbol M_s^{h,N})
 \langle\bar F(s),g_{k\ell}^h(s)\rangle_h\\
 &\quad=\sum_{k,\ell=1}^M I_{\{s<T_k\wedge T_\ell\}}
 \partial_{k\ell}\Psi_s(\boldsymbol M_s^{h,N})
 \left[
 \langle\bar F(s),g_{k\ell}^h(s)\rangle_h
 -\langle\mathbb E\mu_s^N,g_{k\ell}(s)\rangle
 \right],
\end{align*}
where the terms containing $A_{k\ell}$ cancel by
\eqref{eq:finite-dimensional-backward-equation}.  Substitution into
\eqref{eq:stopped-discrete-ito} gives
\begin{align*}
 &\Psi_{t\wedge\tau_R^{h,N}}
 (\boldsymbol M_{t\wedge\tau_R^{h,N}}^{h,N})
 =\Psi_0(0)
 +\sum_{k=1}^M\int_0^{t\wedge\tau_R^{h,N}}
 \partial_k\Psi_s(\boldsymbol M_s^{h,N})\,dM_s^{h,N,k}\\
 &\quad+\frac1{\sqrt N}\sum_{k,\ell=1}^M
 \int_0^{(t\wedge\tau_R^{h,N})\wedge T_k\wedge T_\ell}
 \partial_{k\ell}\Psi_s(\boldsymbol M_s^{h,N})
 \sqrt N\langle F(s)-\bar F(s),g_{k\ell}^h(s)\rangle_h\,ds\\
 &\quad+\sum_{k,\ell=1}^M
 \int_0^{(t\wedge\tau_R^{h,N})\wedge T_k\wedge T_\ell}
 \partial_{k\ell}\Psi_s(\boldsymbol M_s^{h,N})
 \left[
 \langle\bar F(s),g_{k\ell}^h(s)\rangle_h
 -\langle\mathbb E\mu_s^N,g_{k\ell}(s)\rangle
 \right]ds\\
 &\quad+\sum_{k,\ell=1}^M
 \int_0^{(t\wedge\tau_R^{h,N})\wedge T_k\wedge T_\ell}
 \partial_{k\ell}\Psi_s(\boldsymbol M_s^{h,N})
 \langle F^-(s),g_{k\ell}^h(s)\rangle_h\,ds.
\end{align*}
The stopped stochastic integral again has expectation zero. Taking
expectations, setting $t=T$, and then letting $R\to\infty$ gives
\begin{align*}
 \mathbb E\Psi(Z_{h,N})=\Psi_0(0)
 +\frac1{\sqrt N}\sum_{k,\ell=1}^M
 \int_0^{T_k\wedge T_\ell}
 \mathbb E\left[
 \partial_{k\ell}\Psi_s(\boldsymbol M_s^{h,N})
 \sqrt N\langle F(s)-\bar F(s),g_{k\ell}^h(s)\rangle_h
 \right]ds+R_{N,h}.
\end{align*}
The limit $R\to\infty$ is justified as on the particle side, now using
\eqref{eq:discrete-centered-observable-moment},
\eqref{eq:martingale-vector-maximal-moments}, and
\eqref{eq:negative-error}. By the definitions of
$\widehat\Psi_{k\ell,s}$ and $\widehat Z_{h,N}^{k\ell,s}$, the preceding
identity is
\begin{align}
 \mathbb E\Psi(Z_{h,N})=\Psi_0(0)
 &+\frac1{\sqrt N}\sum_{k,\ell=1}^M
 \int_0^{T_k\wedge T_\ell}
 \mathbb E\widehat\Psi_{k\ell,s}
 (\widehat Z_{h,N}^{k\ell,s})\,ds
 +R_{N,h},
 \label{eq:discrete-recursive-identity}
\end{align}
where the remainder is explicitly
\begin{align}
 R_{N,h}={}&
 \sum_{k,\ell=1}^M\int_0^{T_k\wedge T_\ell}
 \mathbb E\left[
 \partial_{k\ell}\Psi_s(\boldsymbol M_s^{h,N})
 \left(
 \langle\bar F(s),g_{k\ell}^h(s)\rangle_h
 -\langle\mathbb E\mu_s^N,g_{k\ell}(s)\rangle
 \right)
 \right]ds\notag\\
 &+\sum_{k,\ell=1}^M\int_0^{T_k\wedge T_\ell}
 \mathbb E\left[
 \partial_{k\ell}\Psi_s(\boldsymbol M_s^{h,N})
 \langle F^-(s),g_{k\ell}^h(s)\rangle_h
 \right]ds.
 \label{eq:one-step-remainder-explicit}
\end{align}

We estimate the two terms in
\eqref{eq:one-step-remainder-explicit}.  Fix
$k,\ell\in\{1,\ldots,M\}$.  First decompose
\begin{align*}
 \langle\bar F(s),g_{k\ell}^h(s)\rangle_h
 -\langle\mathbb E\mu_s^N,g_{k\ell}(s)\rangle&=\langle\bar F(s),
 g_{k\ell}^h(s)-\mathcal I_hg_{k\ell}(s)\rangle_h\\
 &\qquad\quad+\langle\bar F(s),\mathcal I_hg_{k\ell}(s)\rangle_h
 -\langle\mathbb E\mu_s^N,g_{k\ell}(s)\rangle.
\end{align*}
The continuous backward regularity estimate
\eqref{eq:continuous-backward-regularity} gives
\begin{equation*}
 \sup_{0\leq s\leq T_k\wedge T_\ell}
 \|g_{k\ell}(s)\|_{C^4(\mathcal X)}\leq C,
\end{equation*}
and Lemma~\ref{lem:mean-consistency} yields
\begin{align*}
 \sup_{0\leq s\leq T_k\wedge T_\ell}
 \left|\langle\bar F(s),\mathcal I_hg_{k\ell}(s)\rangle_h
 -\langle\mathbb E\mu_s^N,g_{k\ell}(s)\rangle\right|\leq
 C\bigl(h+\mathcal E_{\rm init}(N,h;4)\bigr).
\end{align*}
Moreover, \eqref{eq:mean-bounds-negative-proof} gives
$\sup_{0\leq s\leq T}\|\bar F(s)\|_{L_h^2(\mathcal G_h)}\leq C$.  The argument proving
\eqref{lem53:eq:product} applies on the common interval $[0,T_k\wedge T_\ell]$:
use \eqref{lem53:eq:grad} separately with terminal times $T_k$ and $T_\ell$,
restrict both estimates to this interval, and use
Lemma~\ref{lem:discrete-backward-stability} to bound the discrete gradients.
Thus,
\begin{align*}
 &\int_0^{T_k\wedge T_\ell}
 \left|\langle\bar F(s),
 g_{k\ell}^h(s)-\mathcal I_hg_{k\ell}(s)\rangle_h\right|ds\\
 &\leq \sup_{0\leq s\leq T}\|\bar F(s)\|_{L_h^2(\mathcal G_h)}
 \int_0^{T_k\wedge T_\ell}\|g_{k\ell}^h(s)-\mathcal I_hg_{k\ell}(s)\|_{L_h^2(\mathcal G_h)}\,ds
 \leq Ch.
\end{align*}

By \eqref{eq:kolmogorov-contraction},
\begin{equation*}
 |\partial_{k\ell}\Psi_s(y)|
 \leq CK_{q,\rho}(\Psi)(1+|y|)^\rho.
\end{equation*}
Taking $p=2\max\{1,\rho\}$ in
\eqref{eq:martingale-vector-maximal-moments} and taking \eqref{eq:intro-scaling} into account, we obtain
\begin{equation*}
 \sup_{\substack{N,K\in\mathbb N,\ N\geq3,\ K\geq7\\
 h=2\pi/K,}}
 \mathbb E\sup_{0\leq s\leq T}
 (1+|\boldsymbol M_s^{h,N}|)^{2\rho}\leq C_\rho
\end{equation*}
and, in particular,
\begin{equation*}
 \sup_{0\leq s\leq T}
 \mathbb E|\partial_{k\ell}\Psi_s
 (\boldsymbol M_s^{h,N})|
 \leq CK_{q,\rho}(\Psi).
\end{equation*}
Combining the preceding three estimates, we obtain
\begin{align*}
 &\int_0^{T_k\wedge T_\ell}
 \mathbb E\Bigl[|\partial_{k\ell}\Psi_s
 (\boldsymbol M_s^{h,N})|
 \big|\langle\bar F(s),g_{k\ell}^h(s)\rangle_h
 -\langle\mathbb E\mu_s^N,g_{k\ell}(s)\rangle\big|\Bigr]ds\\
 &\qquad\leq CK_{q,\rho}(\Psi)
 \bigl(h+\mathcal E_{\rm init}(N,h;4)\bigr).
\end{align*}

For the term containing $F^-$, Lemma~\ref{lem:discrete-backward-stability} gives
$\sup_{0\leq s\leq T}\|g_{k\ell}^h(s)\|_{L_h^2(\mathcal G_h)}\leq C$.  Hence
\begin{align*}
 &\mathbb E\int_0^{T_k\wedge T_\ell}
 |\partial_{k\ell}\Psi_s(\boldsymbol M_s^{h,N})|
 |\langle F^-(s),g_{k\ell}^h(s)\rangle_h|\,ds\\
 &\quad\leq CK_{q,\rho}(\Psi)
 \mathbb E\int_0^T
 (1+|\boldsymbol M_s^{h,N}|)^\rho
 \|F^-(s)\|_{L_h^2(\mathcal G_h)}\|g_{k\ell}^h(s)\|_{L_h^2(\mathcal G_h)}\,ds\\
 &\quad\leq CK_{q,\rho}(\Psi)
 \left(\mathbb E\sup_{0\leq s\leq T}
 (1+|\boldsymbol M_s^{h,N}|)^{2\rho}\right)^{1/2}
 \left(\mathbb E\sup_{0\leq s\leq T}
 \|F^-(s)\|_{L_h^2(\mathcal G_h)}^2\right)^{1/2}\\
 &\quad\leq CK_{q,\rho}(\Psi)\mathcal E_{\rm neg}(N,h),
\end{align*}
where the last inequality follows from
\eqref{eq:martingale-vector-maximal-moments} and
\eqref{eq:negative-error}.
These bounds give \eqref{eq:one-step-remainder}.  Subtracting
\eqref{eq:particle-recursive-identity} from
\eqref{eq:discrete-recursive-identity} proves \eqref{eq:one-step-comparison}.  This completes the proof. 
\end{proof}

We are now ready to prove Theorem \ref{thm:intro-main}.


\begin{proof}[Proof of Theorem \ref{thm:intro-main}]
Let $\Psi\in C^2(\mathbb R^M)$ satisfy
\begin{equation}\label{eq:test-function-normalization}
 \Psi(0)=0,\qquad
 \max\{\|D\Psi\|_{L^\infty(\mathbb R^M)},\|D^2\Psi\|_{L^\infty(\mathbb R^M)}\}\leq1.
\end{equation}
By Proposition~\ref{prop:one-step-comparison},
\begin{align}
 |\mathbb E\Psi(Z_{h,N})-\mathbb E\Psi(Z_N)|
 \leq{}&\frac1{\sqrt N}\sum_{k,\ell=1}^M
 \int_0^{T_k\wedge T_\ell}
 \left(\mathbb E|R_{h,k\ell}(s)|+
 \mathbb E|R_{k\ell}(s)|\right)ds\nonumber\\
 &+C\left(h+\mathcal E_{\rm init}(N,h;4)
 +\mathcal E_{\rm neg}(N,h)\right),
 \label{eq:first-recursion-bound}
\end{align}
where
\begin{align*}
 R_{k\ell}(s)&=\sqrt N\langle\mu_s^N-\mathbb E\mu_s^N,
 g_{k\ell}(s)\rangle,\\
 R_{h,k\ell}(s)&=\sqrt N\langle F(s)-\bar F(s),
 g_{k\ell}^h(s)\rangle_h.
\end{align*}
Here \eqref{eq:kolmogorov-contraction} and
\eqref{eq:test-function-normalization} give
$|\widehat\Psi_{k\ell,s}(y,r)|\leq |r|$.

The two quantities on the right of
\eqref{eq:first-recursion-bound} are uniformly integrable.  Independence of the
particles and centering give
\begin{equation}\label{eq:particle-auxiliary-moment}
 \mathbb E|R_{k\ell}(s)|^2
 =\frac1N\sum_{n=1}^N
 \operatorname{Var}\big(g_{k\ell}(s,Z_s^n)\big)
 \leq\|g_{k\ell}(s)\|_{L^\infty(\mathcal X)}^2\leq C.
\end{equation}
For the discrete field, let $\chi^h(r)$, $0\leq r\leq s$, solve the discrete backward
problem with terminal value $g_{k\ell}^h(s)$.  The forward--backward martingale
identity yields
\begin{equation*}
 R_{h,k\ell}(s)=\sqrt2\sum_{z\in\mathcal G_h}
 \int_0^s\langle\mathcal B_{h,z}(F(r)),\chi^h(r)\rangle_h\,d\beta_z(r).
\end{equation*}
The terminal value is uniformly bounded by
Lemma~\ref{lem:discrete-backward-stability}.  The discrete energy estimate
\eqref{eq:general-backward-energy} gives
\begin{equation}\label{eq:auxiliary-backward-energy}
 \int_0^s\|\partial_\theta^h\chi^h(r)\|_{L_h^2(\mathcal G_h)}^2dr
 \leq\frac12\|g_{k\ell}^h(s)\|_{L_h^2(\mathcal G_h)}^2\leq C.
\end{equation}
Using the quadratic-variation identity \eqref{eq:discrete-carre-du-champ}, \eqref{es-3} with $p=1$, and
\eqref{eq:auxiliary-backward-energy}, we obtain
\begin{align*}
 \mathbb E|R_{h,k\ell}(s)|^2
 &=2\mathbb E\int_0^s
 \langle F^+(r),|\partial_\theta^h\chi^h(r)|^2\rangle_h\,dr\\
 &\leq2\mathbb E\sup_{\substack{z\in\mathcal G_h\\0\leq r\leq T}}F_z^+(r)
 \int_0^s\|\partial_\theta^h\chi^h(r)\|_{L_h^2(\mathcal G_h)}^2dr\leq C.
\end{align*}
Cauchy--Schwarz bounds the time integral in
\eqref{eq:first-recursion-bound} by a constant depending on $M,T$, the test
functions, and $f_{0,\min},f_{0,\max}$, but independent of $N$ and $h$.
We conclude that
\begin{equation*}
 |\mathbb E\Psi(Z_{h,N})-\mathbb E\Psi(Z_N)|
 \leq C\left(N^{-1/2}+h+\mathcal E_{\rm init}(N,h;4)
 +\mathcal E_{\rm neg}(N,h)\right).
\end{equation*}
This estimate holds uniformly over all $\Psi$ satisfying
\eqref{eq:test-function-normalization}.  Recalling the definition
\eqref{eq:weak-distance},
\begin{align*}
 d_{-2}(Z_{h,N},Z_N)
 &=\sup_{\substack{\Psi\in C^2(\mathbb R^M),\ \Psi(0)=0\\
 \max\{\|D\Psi\|_{L^\infty(\mathbb R^M)},\|D^2\Psi\|_{L^\infty(\mathbb R^M)}\}\leq1}}
 \left|\mathbb E\Psi(Z_{h,N})-\mathbb E\Psi(Z_N)\right|\\
 &\leq C\left(N^{-1/2}+h+\mathcal E_{\rm init}(N,h;4)
 +\mathcal E_{\rm neg}(N,h)\right),
\end{align*}
and this concludes the proof.
\end{proof}

\appendix
\renewcommand{\theequation}{\thesection.\arabic{equation}}

\section{Construction of well-prepared initial data}
\label{app:initial-data}

\begin{proof}[Proof of Lemma~\ref{lem:well-prepared-initial-data}]
Set $\varepsilon=N^{-1/3}$ and
\begin{equation*}
 g_0^N(y):=\sum_{k=1}^N\frac{I_{A_k^N}(y)}{N|A_k^N|},
 \qquad f_0:=\varrho_\varepsilon*g_0^N,
\end{equation*}
where $\varrho_\varepsilon$ is the $2\pi$-periodization of
$\varepsilon^{-3}\varrho(\cdot/\varepsilon)$ for a non-negative smooth kernel
$\varrho$ supported in the unit ball of $\mathbb R^3$ with integral one, and the convolution is taken on $\mathcal X$.  Since $g_0^N$ has total mass one and
$1/b\leq g_0^N\leq1/a$ almost everywhere, $f_0$ is a smooth probability density
with the same bounds everywhere.

For every $\eta\in C^1(\mathcal X)$, the diameter condition gives
\begin{align*}
 \left|\langle\mu_0^N,\eta\rangle-\int_{\mathcal X}g_0^N(y)\eta(y)\,dy\right|\leq\sum_{k=1}^N\frac1{N|A_k^N|}
 \int_{A_k^N}|\eta(z_k^0)-\eta(y)|\,dy
 \leq CC_{\rm wp}\varepsilon\|\eta\|_{C^1(\mathcal X)}.
\end{align*}
The support of the kernel and the unit mass of $g_0^N$ also imply
\begin{equation*}
 \left|\int_{\mathcal X}(f_0-g_0^N)\eta\,dy\right|
 \leq C\varepsilon\|\eta\|_{C^1(\mathcal X)}.
\end{equation*}
Finally, the cell-average definition of $F_{0,h}$ yields
\begin{align*}
 \left|\langle F_{0,h},\mathcal I_h\eta\rangle_h
 -\int_{\mathcal X}f_0(y)\eta(y)\,dy\right|=\left|\sum_{z\in\mathcal G_h}\int_{Q_z}f_0(y)
 \bigl(\eta(z)-\eta(y)\bigr)\,dy\right|
 \leq Ch\|\eta\|_{C^1(\mathcal X)},
\end{align*}
because every cell has diameter at most $Ch$ and $f_0$ has total mass one.
Combining these three estimates gives
$\mathcal E_{\rm init}(N,h;4)\leq C(N^{-1/3}+h)$.  Since
\eqref{eq:intro-scaling} implies $N^{-1/3}\leq Ch$, this proves
\eqref{eq:initial-consistency-assumption}.
\end{proof}

\noindent{\bf  Acknowledgements.}\quad Research was sponsored by the Army Research Office and was accomplished under Grant Number W911NF-23-1-0230. The views and conclusions contained in this document are those of the authors and should not be interpreted as representing the official policies, either expressed or implied, of the Army Research Office or the U.S. Government. The U.S. Government is authorized to reproduce and distribute reprints for Government purposes notwithstanding any copyright notation herein.

\subsection*{Declaration of AI-Assisted Technologies}

The authors acknowledge the use of OpenAI's ChatGPT 5.6 Pro and Anthropic's Claude Opus 5.5 to improve the language
and presentation of the manuscript.  The principal ideas, mathematical arguments,
and proof strategies were developed and independently verified by the authors.
Before the release of both GPT-5.6 and Opus 5.5, the authors had already completed most of the
calculations, as well as drafts of Sections~\ref{sec-2}--\ref{sec:stochastic-estimates}
and Lemma~\ref{lem:test-flow-consistency}.  AI assistance with the mathematical content was limited to formulating elementary calculations in Section \ref{sec:weak-error}, such as Taylor expansions, to improve the efficiency of writing the paper. These calculations can be readily verified by a human. 

\bibliographystyle{alpha}
\bibliography{reference}

\end{document}